\documentclass[11pt,review]{elsarticle} 
\usepackage{amsmath,amsthm,amssymb,mathrsfs,amsfonts}
\usepackage{dsfont}
\usepackage[margin=2cm]{geometry}
\usepackage{setspace,caption}
\usepackage{ulem}
\usepackage{latexsym}
\usepackage{epsfig}
\usepackage{graphicx}
\usepackage{booktabs}
\usepackage{graphicx}
\usepackage{subcaption}
\usepackage{caption}
\usepackage{color}
\usepackage{float}
\usepackage{natbib}
\usepackage{times}
\usepackage{tikz}
\usetikzlibrary{shapes,arrows}
\usetikzlibrary{matrix,arrows,positioning}
\usetikzlibrary{decorations.pathreplacing, calligraphy}
\usepackage{longtable}
\usepackage{multirow}
\usepackage[hyperfigures=true,bookmarksnumbered,colorlinks,linkcolor=blue,urlcolor=blue,citecolor=blue,bookmarks,plainpages=false,pdfpagelabels,hyperfootnotes=true]{hyperref}
\usepackage[font=normalsize]{caption}
\usepackage{algorithm}
\usepackage{algpseudocode}
\usepackage{tabularx}
\biboptions{sort&compress}
\newtheorem{thm}{Theorem}[section]

\newtheorem{proposition}[thm]{Proposition}

\newtheorem{rem}[thm]{Remark}
\newtheorem{definition}[thm]{Definition}

\numberwithin{equation}{section}

\newcommand{\D}{\displaystyle}

\allowdisplaybreaks[4]
\usepackage{lineno}
\makeatletter
\long\def\MaketitleBox{%
  \resetTitleCounters
  \def\baselinestretch{1}%
  \begin{center}%
   \def\baselinestretch{1}%
    \Large\@title\par\vskip18pt
    \normalsize\elsauthors\par\vskip10pt
    \footnotesize\itshape\elsaddress\par\vskip36pt
    \end{center}%
   }
\makeatother
\makeatletter
\def\ps@pprintTitle{%
  \let\@oddhead\@empty
  \let\@evenhead\@empty
  \def\@oddfoot{\reset@font\hfil\thepage\hfil}
  \let\@evenfoot\@oddfoot
}
\makeatother

\author[a]{Leila Mirsaleh Kohan}
\author[b]{Maia Martcheva}
\author[a]{Necibe Tuncer}
\cortext[a]{Corresponding author: Necibe Tuncer, Email ntuncer@fau.edu}
\address[a]{Department of Mathematics and Statistics, Florida Atlantic University}
\address[b]{Department of Mathematics, University of Florida}
\begin{document} 
\title{Can dynamical systems be uniquely identified from time-series data? A study of identifiability and uncertainty quantification  in data-driven dynamical system identification}   

\begin{abstract}
Sparse regression methods have become widely used for identifying governing differential equations directly from time-series data. However, the effects of measurement noise and the nonuniqueness of equation discovery remain incompletely understood. In this work, we investigate the uncertainty associated with sparse identification of dynamical systems using Sequential Thresholded Least Squares (STLS) and the Least Absolute Shrinkage and Selection Operator (LASSO). We propose a Monte Carlo simulation framework to quantify the uncertainty of the identified models under repeated noisy realizations of the observed states, using exact time derivatives so that the effect of measurement noise is isolated from that of numerical differentiation. An average relative error (ARE) is introduced to assess model recovery and classify the reliability of the identified equations. The proposed framework is illustrated using four representative dynamical systems: logistic growth, a linear oscillator, a predator--prey model, and a within-host HIV infection model. The numerical examples show that equation discovery from a single trajectory may not be unique, since different sparse models can generate identical or nearly identical observed dynamics. For the linear oscillator, we show analytically that measurement noise does not merely perturb the parsimonious model but systematically selects a different, non-parsimonious representation, namely the one that is least sensitive to noise along the observed trajectory; this representation agrees with the true system on the observed orbit but behaves differently away from it. The examples also demonstrate that the recoverability of the governing equations depends strongly on the underlying dynamical system. In several of the examples, the identified models preserve the underlying dynamics even when the recovered equations differ substantially from the true governing equations. These results show that uncertainty in sparse equation discovery should be assessed not only through coefficient recovery, but also through the ability of the identified model to reproduce the underlying dynamics.
\end{abstract}
\maketitle

\bigskip


\section{Introduction}

The discovery of governing equations directly from time-series data has emerged as a central challenge
in modern mathematical modeling of physical and biological systems. Traditionally, differential equation
models have been derived from first principles, encoding prior mechanistic knowledge about the system
under study. However, the increasing availability of high-resolution experimental datasets and advances
in computational methods have opened a complementary pathway: using data itself to learn the structure
of the underlying dynamical system~\cite{Brunton2016, cunhajr2026}. This data-driven paradigm, often
situated within the broader field of Scientific Machine Learning (SciML), seeks to bridge the interpretability
of mechanistic models with the flexibility of modern statistical and machine learning approaches.

A central challenge in this context is the tension between model expressiveness and parsimony.
While deep neural networks are highly flexible, they lack the mechanistic interpretability required
in applications such as infectious disease modeling, where the goal is not merely prediction
but the identification of dynamical mechanisms \cite{Raissi2019, Rudin2019}. Sparse regression methods offer a principled resolution
to this tension: by searching for the most parsimonious representation of the vector field within
a prescribed library of candidate functions, they yield human-readable differential equations
directly from data \cite{Brunton2016}.

Among the most influential frameworks in this area is Sparse Identification of Nonlinear Dynamics
(SINDy), introduced by Brunton, Proctor, and Kutz~\cite{Brunton2016}. SINDy recasts equation
discovery as a sparse regression problem: given a library of candidate basis functions, the governing
equations are assumed to involve only a small number of active terms. The algorithm identifies these
terms by solving a sequentially thresholded least-squares procedure, iteratively eliminating coefficients
whose magnitudes fall below a prescribed threshold. This approach has been extended and refined in
numerous subsequent works~\cite{kaheman2020, schaeffer2017, zhang2018, schaeffer2018,
quade2018, tran2017}. Sparse regression methods have been applied to the discovery of ordinary differential equations~\cite{schaeffer2017, quade2018} and partial differential equations~\cite{Rudy2017}. Parallel developments in symbolic regression, including packages such as PySR~\cite{brum2025}, and Universal Differential Equations (UDEs)~\cite{rackauckas2020, philipps2025}, have further expanded the space of discoverable model structures through evolutionary algorithms and neural networks, respectively. In high-dimensional settings, latent coordinate transformation methods
combine deep autoencoders with sparse representations of governing dynamics to simultaneously learn intrinsic
coordinates and the governing dynamics within those coordinates~\cite{Champion2019}.

The algorithmic core of sparse identification rests on regularized least-squares formulations that
promote sparsity. Two principal approaches have been widely adopted: Sequential Thresholded Least
Squares (STLS)~\cite{Brunton2016}, an iterative hard-thresholding algorithm designed specifically
for the SINDy framework, and the Least Absolute Shrinkage and Selection Operator
(LASSO)~\cite{Tibshirani1996}, a convex $\ell_1$-penalized regression method. STLS alternates
two steps. Starting from the least-squares solution
\begin{equation}
	\boldsymbol{\omega}^{(0)} = \arg\min_{\boldsymbol{\omega}} \|\mathbf{z} - \Phi(\mathbf{x})\boldsymbol{\omega}\|_2^2,
\end{equation}
it (i) sets to zero every coefficient whose magnitude falls below a threshold $\lambda$, and
(ii) refits the remaining coefficients by least squares using only the corresponding columns of $\Phi$.
These two steps are repeated until the set of active terms no longer changes. LASSO instead solves
the single convex problem
\begin{equation}
	\min_{\boldsymbol{\omega}} \|\mathbf{z} - \Phi(\mathbf{x})\boldsymbol{\omega}\|_2^2
	+ \lambda\|\boldsymbol{\omega}\|_1,
\end{equation}
in which sparsity arises from the $\ell_1$ penalty. (We use $\lambda$ for both the STLS threshold
and the LASSO penalty; the meaning is clear from context.)
The two methods differ in how sparsity is enforced. STLS
uses hard thresholding: the threshold gives direct control over the smallest admissible coefficient,
but the selected model can change abruptly as the threshold is varied. LASSO uses continuous
shrinkage, which makes the selected model vary more smoothly with $\lambda$ but biases the
magnitudes of the retained coefficients toward zero. In principle, both tuning parameters can be
chosen by data-driven criteria such as cross-validation. In the experiments reported here, the
LASSO parameter is selected by cross-validation, whereas the STLS threshold is fixed for each
example; we return to the consequences of this asymmetry in Section~\ref{sec:conclusion}.

Despite the growing adoption of these methods, fundamental questions about the uniqueness and
reliability of equation discovery remain incompletely resolved. The inverse problem of recovering
a vector field from state trajectory data can be ill-posed: a single trajectory reveals the vector
field only on the set of states it visits, so even in the idealized, noise-free
setting, multiple distinct vector fields may generate the same observed trajectory. For instance,
if the state variables satisfy an algebraic constraint---as when $(x_1(t), x_2(t)) = (\cos t, \sin t)$
lies on the unit circle---then infinitely many polynomial vector fields reproduce the same observed dynamics,
and sparsity alone may not uniquely identify the true governing equations. In the presence of
measurement noise, this non-uniqueness is compounded: different noisy realizations of the data
may yield structurally distinct sparse models, all of which reproduce the observed dynamics similarly well.

In this paper, we investigate the identifiability and uncertainty of sparse dynamical system
identification in biological settings. We employ both STLS and LASSO to recover governing
equations from synthetic data generated by four representative dynamical systems: logistic growth,
a linear oscillator, a predator--prey system, and a within-host HIV infection model. Working with
both noiseless data and data contaminated by Gaussian noise at multiple levels, we argue that the
problem of identifying the mechanistic form of a dynamical system from data is ill-posed both
structurally and practically. The candidate model terms are drawn from a library of multivariate
polynomials up to a prescribed degree. We demonstrate, through concrete examples, that the vector
field may admit multiple polynomial representations when the state variables satisfy an algebraic
relation, and that even in the scalar case, modest noise levels may lead the methods to recover
an alternative model whose trajectories closely match those of the true system, despite differing
in structure. For the linear oscillator, we further show analytically that noise in the regressors
systematically favors the representation that is least sensitive to perturbations of the state along the
observed orbit, rather than the most parsimonious one. To systematically quantify this uncertainty, we propose a Monte Carlo simulation
framework that generates repeated noisy realizations of the data and introduces an Average Relative
Error (ARE) metric to classify the reliability of model recovery. Throughout, the regression targets are the
exact time derivatives. Our results therefore describe a best-case setting in which numerical differentiation of
noisy data, often the dominant source of error in practice, plays no role.

The paper is organized as follows. In Section~\ref{sec:formulation} we formulate the equation discovery
problem and analyze non-identifiability from a single trajectory. In Section~\ref{model} we describe
the Monte Carlo framework for uncertainty quantification and the reliability criterion.
In Section~\ref{sec:experiments} we present numerical experiments on the four examples.
In Section~\ref{sec:conclusion} we discuss the implications of our results for the interpretation
and validation of data-driven models. Implementation details of STLS and additional sensitivity
analyses are given in the Appendices.

\section{Learning Dynamics from Data}\label{sec:formulation}
Machine learning algorithms rely on training data to capture input--output relationships and are usually designed for prediction rather than mechanistic understanding. In infectious disease modeling, by contrast, the goal is not only to predict outcomes from data but also to uncover the dynamical mechanisms that drive disease processes. With the growing availability of large experimental datasets and advances in computational methods, it has become possible to use the data themselves to derive ODE models. The data then guide model formulation, and the resulting representations both capture the system dynamics and remain mechanistically interpretable. To introduce the methodology, we consider time-series data
$\{t_k,\mathbf{x}(t_k)\}_{k=1}^{m}$, sampled for each state
variable at discrete times $t_1,\ldots,t_m$, where $\mathbf{x}(t)\in\mathbb{R}^d$. Our goal is to recover
the governing dynamics described by the autonomous first-order system
\begin{equation}  
\label{dyn_sys}  
\frac{d\mathbf{x}}{dt} = f(\mathbf{x}(t)), \qquad f:\mathbb{R}^d\to\mathbb{R}^d.
\end{equation}  
The (possibly noisy) measurements of the state $\mathbf{x}(t)$ provide the information needed to estimate the unknown vector field $f$. Each component $f_j$ is approximated by a linear combination of candidate basis functions $\{\phi_1(\mathbf{x}),\ldots,\phi_n(\mathbf{x})\}$,
\[
f_j(\mathbf{x}) \approx \sum_{i=1}^n \omega_{ij} \, \phi_i(\mathbf{x}), \qquad j=1,\ldots,d.
\]  
This representation converts the task of discovering the dynamics into a linear regression problem for each component,
\begin{equation}
\label{lin_sys}
z = \Phi (\mathbf{x}) \omega,
\end{equation}
where $\Phi (\mathbf{x}) = [\phi_1(\mathbf{x})\; \; \phi_2(\mathbf{x}) \; \;\cdots \; \; \phi_n(\mathbf{x})] \in \mathbb{R}^{m\times n}$ is the library of basis functions evaluated at the data points $\mathbf{x}(t_k)$, $k=1,\ldots,m$, $\omega = (\omega_1,\ldots,\omega_n)^\top$ is the coefficient vector for the component under consideration, and $z \in \mathbb{R}^{m}$ is an approximation of the corresponding component of the time derivative $\mathbf{x}'$ at the sampling times. The library must be rich enough to capture the nonlinear dynamics present in the data; at the same time, we seek the model with the fewest active terms that describes the data. Sparsity is promoted by solving \eqref{lin_sys} with STLS or with the $\ell_1$-regularized least-squares problem (LASSO) described in the Introduction. (Ridge regression, $\min_\omega \|z-\Phi\omega\|_2^2+\lambda\|\omega\|_2^2$, stabilizes ill-conditioned problems but does not by itself produce sparse solutions.)

Among the many methods developed for this problem \cite{Brunton2016, kaheman2020, schaeffer2017, zhang2018, daniels2015, schaeffer2018, quade2018, tran2017, Rudy2017}, an alternative to sequential thresholding is the thresholded sparse Bayesian algorithm \cite{zhang2018}, which prunes coefficients with small weights within an iterative probabilistic framework. Like many machine learning algorithms, data-driven discovery of dynamical systems requires densely sampled data and is highly sensitive to measurement noise. Moreover, the derivatives of the states are not observed directly and must be estimated from noisy measurements, which introduces additional error into the model learning process. In this study, we quantify the uncertainty in learning dynamics from data in a controlled setting. We generate synthetic datasets from a known model, which allows us to compute the derivatives exactly, and use the synthetic, noise-contaminated state signals to recover the underlying vector field $f$. The difference between the recovered and the true generating model provides a quantitative measure of the uncertainty in the learning process. We compare sequential thresholding (as in the original SINDy formulation \cite{Brunton2016}) with LASSO regularization \cite{Tibshirani1996}.

\subsection{Can we uniquely identify dynamical systems from time-series data?}\label{sec:identifiability}
Before proceeding, we discuss the well-posedness of discovering dynamics from time-series data of the state variables. We study well-posedness in an ideal setting in which a smooth state trajectory is known exactly; that is, the curve $\mathbf{x}(t)$ is given, and we ask whether there is a unique function $f$ such that 
$$\mathbf{x}'(t) = f(\mathbf{x}(t)).$$
Let $\mathcal{M}=\{\mathbf{x}(t)\}$ denote the set of states visited by the data. The data constrain $f$ only on $\mathcal{M}$. Within a library $\{\phi_1,\ldots,\phi_n\}$, the coefficients are therefore uniquely determined by the data if and only if no nonzero combination of library functions vanishes on $\mathcal{M}$, that is, if and only if $\Phi$ evaluated on $\mathcal{M}$ has full column rank. This always holds for polynomial libraries if $\mathcal{M}$ contains an open set, since a polynomial that vanishes on an open set is identically zero. It may fail, however, when $\mathcal{M}$ is a single trajectory, which is a one-dimensional curve in $\mathbb{R}^d$. In that case, two different functions can produce the same observed trajectory, and the dynamics cannot be uniquely determined from that trajectory, even in the absence of noise. The following example shows that this situation arises in practice. Let $\mathbf{x}(t) = (x_1(t),x_2(t)) = (\cos t,\sin t)$. The functions $f(\mathbf{x}) = (-x_2,x_1)$ and $g(\mathbf{x}) = (-x_2 x_1^2 - x_2^3,\; x_1^3 +x_1x_2^2)$ both satisfy
$$\mathbf{x}'(t) = f(\mathbf{x}(t)) = g(\mathbf{x}(t)), \qquad \mathbf{x}(0) = (1,0).$$
The mechanism is transparent: $g(\mathbf{x})=(x_1^2+x_2^2)\,f(\mathbf{x})$, so $g=f$ on the unit circle $\mathcal{M}=\{x_1^2+x_2^2=1\}$, which is the only set the data visit. More generally, for any function $h:\mathbb{R}^2\to\mathbb{R}^2$, the vector field
\begin{equation}\label{eq:family}
\tilde f(\mathbf{x}) = f(\mathbf{x}) + (x_1^2+x_2^2-1)\,h(\mathbf{x})
\end{equation}
coincides with $f$ on $\mathcal{M}$ and therefore reproduces the same trajectory. Thus, even when the smooth trajectory $(\cos t,\sin t)$ is known exactly, infinitely many vector fields are consistent with it. The vector fields agree on the visited set $\mathcal{M}$ but differ away from it. In terms of the rank condition above, the cubic polynomials $(x_1^2+x_2^2-1)(a+bx_1+cx_2)$ lie in the span of the degree-3 monomial library and vanish on $\mathcal{M}$, so $\Phi$ is rank deficient on the data. This non-uniqueness arises because the data constrain $f$ only on $\mathcal{M}$; it does not contradict identifiability results that assume knowledge of $f$ on an open subset of $\mathbb{R}^d$.

In practice, equation discovery selects a parsimonious model by sparse regression (e.g., STLS or LASSO). Although the inverse problem is ill-posed in the above sense, imposing sparsity provides a natural criterion for selecting one candidate model. In the present example, this criterion selects $f(\mathbf{x}) = (-x_2, x_1)$, since it involves the fewest terms.

The ambiguity is a consequence of insufficient excitation rather than an intrinsic impossibility. If data are available from several trajectories that lie on different invariant sets, for example oscillator orbits of different radii obtained from different initial conditions, then the stacked library matrix generally regains full column rank. The perturbations in \eqref{eq:family} are then no longer invisible, because a single function $h$ cannot make $(x_1^2+x_2^2-1)h$ vanish on circles of several radii unless $h$ vanishes there. Such experimental designs are often unavailable in biological applications, where typically only one trajectory per individual or population is observed.

In an idealized setting in which a state trajectory is known exactly (i.e., free of noise), equation discovery is well posed only if there is a unique parsimonious model consistent with the data and the model-selection method identifies it. In practice, however, the system is observed only at discrete time points, and the measured states are contaminated with noise. Under these conditions, sparse regression methods such as STLS or LASSO may not reliably recover the true parsimonious model, and the discovered dynamics can be sensitive to noise, sampling frequency, and regularization choices. This motivates quantifying the uncertainty in the discovery of governing equations and defining a metric for reliable model recovery from noisy, discretely sampled data.

\section{Quantifying Uncertainty in Identified Dynamical Systems}\label{model}

To assess the uncertainty associated with the sparse identification of dynamical systems in the presence of noise, we use a Monte Carlo simulation framework. Each step of the procedure is described below.

\begin{enumerate}
\item Consider a dynamical system of the form
\[
\mathbf{x}'(t) = f(\mathbf{x}(t)),
\]
where the vector field $f$ is known. We solve this system numerically to obtain the noise-free state trajectory $\mathbf{x}(t)$ at the sampling times $t_1,\ldots,t_m$ and construct a candidate library of basis functions
\[
\Phi(\mathbf{x}) = \big[ \phi_0(\mathbf{x})\;\; \phi_1(\mathbf{x})\;\; \cdots \;\; \phi_n(\mathbf{x}) \big].
\]
Since the true dynamics are known and lie in the span of the library, each component of the vector field can be represented exactly as
\[
f_j(\mathbf{x}) = \Phi(\mathbf{x})\,\hat{\omega}_j,
\]
where $\hat{\omega}_j = (\hat{\omega}_{0j},\ldots,\hat{\omega}_{nj})^\top$ denotes the true coefficient vector of the $j$-th equation.

\item To emulate experimental measurement error, we generate $M=1000$ synthetic \emph{state} trajectories by contaminating the true trajectory with independent additive Gaussian noise:
\[
\tilde{x}_{i,j}(t_k) = x_j(t_k) + \sigma_0\, \varepsilon_{i,j,k}, 
\qquad 
\varepsilon_{i,j,k} \sim \mathcal{N}(0,1),
\quad i=1,\ldots,M,
\]
 The noise level $\sigma_0$ is reported as a percentage; for example, $\sigma_0=5\%$ means $\sigma_0=0.05$.

\item For each noisy realization $\tilde{\mathbf{x}}_i$, we estimate the coefficients of each equation by sparse regression,
\[
\omega_j^{(i)} \approx
\arg\min_{\omega}
\;\big\| x_j'(t) - \Phi(\tilde{\mathbf{x}}_i(t))\,\omega \big\|_2^2,
\qquad i=1,\ldots,M,
\]
where the minimization is carried out subject to the sparsity mechanism of the chosen method:
\begin{enumerate}
\item[(a)] \textbf{Sequential Thresholded Least Squares (STLS):} an iterative procedure in which small-magnitude coefficients are set to zero and the remaining active coefficients are refitted by least squares (Algorithm~\ref{alg1}, Appendix~\ref{app:stls}).
\item[(b)] \textbf{LASSO:} an $\ell_1$-regularized regression that enforces sparsity through convex penalization. In all examples we use MATLAB's \texttt{lasso} with its default standardization of the predictors, select the regularization parameter by 10-fold cross-validation with the one-standard-error (1-SE) rule, and refit the selected terms by ordinary least squares to reduce shrinkage bias \cite{Meinhousen2007}. Any deviation from this protocol is stated in the corresponding example.
\end{enumerate}
The regression target is the exact derivative $x_j'(t_k)=f_j(\mathbf{x}(t_k))$, whereas the library is evaluated at the noisy states. This isolates the effect of measurement noise in the regressors from the error introduced by numerical differentiation. The results should therefore be interpreted as a best-case  assessment. In applications, derivatives must be estimated from the noisy data, for example by finite differences, Savitzky--Golay filtering, smoothing splines, or total-variation regularized differentiation, and this typically increases the uncertainty further.

\item For each noisy realization, define the identified derivative of the $j$-th component,
\[
\tilde{x}_{i,j}'(t_k) = \Phi\big(\tilde{\mathbf{x}}_i(t_k)\big)\,\omega_j^{(i)}. 
\]
Recovery accuracy is quantified for each component by the \emph{average relative error} (ARE),
\[
\mathrm{ARE}_j = 100\% \times \frac{1}{M} \sum_{i=1}^M \frac{\big\| \tilde{x}_{i,j}' - x_j' \big\|_2}{\big\| x_j' \big\|_2},
\]
where $\|\cdot\|_2$ denotes the Euclidean norm over the sampling grid $t_1,\ldots,t_m$; because the grids are uniform, this is proportional to a discrete approximation of the $L^2$ norm on the observation interval. For scalar systems we write simply $\mathrm{ARE}$.

\item Compute the average identified model as the ensemble mean of the estimated coefficients over all Monte Carlo simulations,
\[
\bar{\omega}_{kj} = \frac{1}{M} \sum_{i=1}^M \omega_{kj}^{(i)},
\qquad k = 0,\ldots,n.
\]
Because the set of selected terms can vary between realizations, a nonzero averaged coefficient does not imply that the corresponding term was selected in every realization.

\item Repeat the above procedure for the noise levels
\[
\sigma_0 \in \{0\%,\,1\%,\,2\%,\,5\%,\,10\%\},
\]
to assess the robustness of the identified dynamics and the associated uncertainty as a function of measurement noise.
\end{enumerate}

After performing the Monte Carlo simulations (MCS), we classify model recovery using the following criterion.

\begin{definition}\label{def:MR}
The reliability of model recovery is evaluated by comparing the average relative error (ARE) obtained from Monte Carlo simulations with the measurement noise level $\sigma_0$. Model recovery is classified as: 
\begin{enumerate}
    \item[(i)]  Strongly reliable if $\textrm{ARE} \leq \sigma_0,$
    \item[(ii)] Weakly reliable if $\sigma_0 < \textrm{ARE} \leq 10 \sigma_0,$
    \item[(iii)] Unreliable if $\textrm{ARE} >10 \sigma_0.$ 
\end{enumerate}
\end{definition}

\begin{rem}\label{rem:ARE}
The thresholds in Definition~\ref{def:MR} are a pragmatic convention adopted in this paper rather than a general guarantee. Because the identified derivative is evaluated at the noisy states, the ARE has a nonzero noise floor even for the exact coefficients. Replacing $\omega_j^{(i)}$ by $\hat\omega_j$ yields the benchmark
\[
\mathrm{ARE}_j^{\star} = 100\% \times \frac{1}{M}\sum_{i=1}^M \frac{\|\Phi(\tilde{\mathbf{x}}_i)\hat\omega_j - x_j'\|_2}{\|x_j'\|_2},
\]
which depends on the noise scaling, the conditioning of the library, and the geometry of the trajectory. For example, for the linear oscillator in Example~2 the true model gives $\mathrm{ARE}^\star\approx\sqrt{2}\,\sigma_0$, so even exact recovery would be classified as only weakly reliable. Conversely, a low ARE does not imply that the correct terms were selected (Examples~1--3). The ARE should therefore be read together with the structure of the identified model and with its trajectories.
\end{rem}

\begin{figure}
  \centering
  \includegraphics[width=\textwidth]{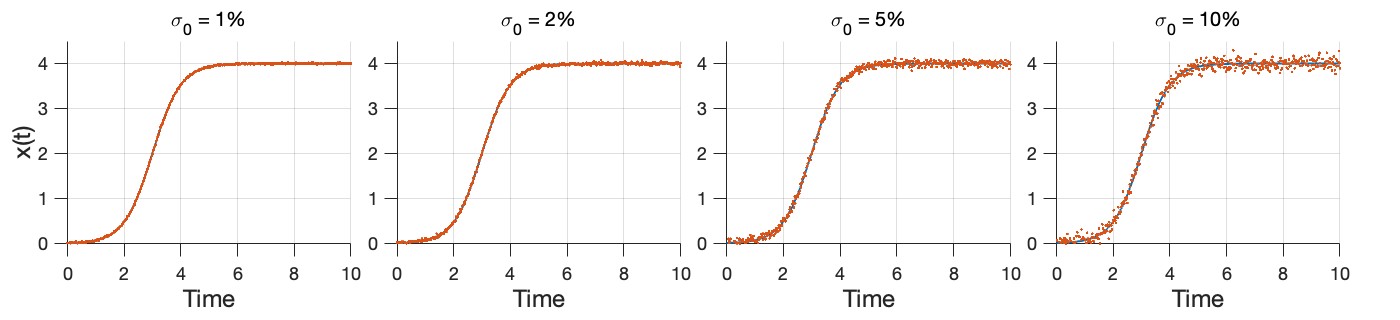}
  \caption{State trajectories of the logistic model $x' = rx(1-x/K)$ showing the true solution $x(t)$ (solid blue) and noisy observations $\tilde{x}(t)$ (red dots) for four noise levels: $\sigma_0 = 1\%, 2\%, 5\%,$ and $10\%$.}
  \label{fig:state_traj_row}
\end{figure}

\section{Simulated High Frequency Data Experiments}\label{sec:experiments}
\textbf{Example 1: Logistic Curve.} We first consider the logistic differential equation
\begin{equation}
\label{logistic}
x' = r x\left(1-\frac{x}{K}\right),
\qquad r=2,\quad K=4,
\end{equation}
with initial condition $x(0)=0.01$. In this example, our objective is
to recover the nonlinear function $f(x)=rx(1-x/K)$ from noisy observations using two identification strategies: STLS and LASSO. We use the monomial library $\Phi(x)=[1,\,x,\,x^2,\,x^3,\,\ldots,\,x^9]$,
for which the logistic model has the exact coefficient vector $
\hat{\omega} = (0,\,r,\,-r/K,\,0,\,0,\,\ldots,\,0),
$ corresponding to the nonzero coefficients $\hat{\omega}_x = 2$ and $\hat{\omega}_{x^2} = -0.5$. We generated synthetic data by numerically solving \eqref{logistic} over the interval $t\in [0,8]$ with time step $\Delta t=2\times10^{-3}$, resulting in $4001$ uniformly spaced observations. Representative noisy realizations are shown in Figure~\ref{fig:state_traj_row}. This sampling density is substantially higher than what is typically available in biological applications but is representative of the dense time-series often required for reliable data-driven equation discovery \cite{Egan2024}. 

\begin{table}[H]
\centering
\caption{Monte Carlo simulation results for the logistic differential equation
$x' = r x (1-x/K)$ with $r=2$ and $K=4$. The optimization problem is solved
using the STLS algorithm with threshold parameter $\lambda = 0.08$,
$M=1000$ Monte Carlo simulations, and a normalized monomial library.
The table lists the true coefficients $\hat{\omega}_i$ of the monomial basis,
the Monte Carlo averages of the identified coefficients, and the average
relative error (ARE) for each noise level $\sigma_0$.}
\label{tab:STLS_logistic_baseline}
\begin{tabular}{lcccccccccc}
\toprule
& $1$ & $x$ & $x^2$ & $x^3$ & $x^4$ & $x^5$ & $x^6$ & $x^7$ & $x^8$ & $x^9$ \\
\midrule
$\hat{\omega}$ (true value)
& 0 & 2 & $-0.5$ & 0 & 0 & 0 & 0 & 0 & 0 & 0 \\
\midrule

\multicolumn{11}{c}{$\sigma_0 = 0\% \quad \mathrm{ARE} = 0\%$} \\
$\displaystyle \frac{1}{M} \sum_{i=1}^M \omega^{(i)}$
& 0 & 2 & $-0.5$ & 0 & 0 & 0 & 0 & 0 & 0 & 0 \\
\midrule

\multicolumn{11}{c}{$\sigma_0 = 1\% \quad \mathrm{ARE} = 2.93\%$} \\
$\displaystyle \frac{1}{M} \sum_{i=1}^M \omega^{(i)}$
& 0 & 1.9541 & $-0.4668$ & $-0.0055$ & 0 & 0 & 0 & 0 & 0 & 0 \\
\midrule

\multicolumn{11}{c}{$\sigma_0 = 2\% \quad \mathrm{ARE} = 4.35\%$} \\
$\displaystyle \frac{1}{M} \sum_{i=1}^M \omega^{(i)}$
& 0 & 1.9893 & $-0.4940$ & $-0.0008$ & 0 & 0 & 0 & 0 & 0 & 0 \\
\midrule

\multicolumn{11}{c}{$\sigma_0 = 5\% \quad \mathrm{ARE} = 14.95\%$} \\
$\displaystyle \frac{1}{M} \sum_{i=1}^M \omega^{(i)}$
& 0 & 1.8464 & $-0.4416$ & $-0.0046$ & 0 & 0 & 0 & 0 & 0 & 0 \\
\midrule

\multicolumn{11}{c}{$\sigma_0 = 10\% \quad \mathrm{ARE} = 20.88\%$} \\
$\displaystyle \frac{1}{M} \sum_{i=1}^M \omega^{(i)}$
& $0.0014$ & 1.9007 & $-0.4733$ & 0 & 0 & 0 & 0 & 0 & 0 & 0 \\
\bottomrule
\end{tabular}
\end{table}

We first evaluate the uncertainty associated with STLS-based model recovery using the Monte Carlo simulations described in Section~\ref{model}. For each noise level
\[
\sigma_0 \in \{1\%,\,2\%,\,5\%,\,10\%\},
\]
we generated $M=1000$ independent noisy realizations of the state trajectory. Throughout this example, we used a threshold parameter $\lambda = 0.08$ and a normalized monomial library.
 
In the noise-free case ($\sigma_0=0\%$), the time derivatives are exact and the true logistic model belongs to the candidate monomial library, so STLS is expected to recover the governing equation exactly. As expected, the average relative error (ARE) is zero and STLS recovers the logistic model exactly. As the noise level increases, the $\mathrm{ARE}$ increases accordingly. Specifically, we observe $\mathrm{ARE}$ values of $2.93\%$, $4.35\%$, $14.95\%$, and $20.88\%$
for noise levels $\sigma_0 = 1\%, 2\%, 5\%,$ and $10\%$, respectively (see Table~\ref{tab:STLS_logistic_baseline}). According to Definition \ref{def:MR}, these results indicate that model recovery using STLS is weakly reliable. Because STLS recovery may depend on the threshold parameter and the amount of observed data, we also performed sensitivity analyses using alternative threshold values and a longer observation interval. These results are reported in Appendix~\ref{app:sensitivity}. Although the numerical errors vary with the threshold and observation window, the overall conclusion remains unchanged: recovery accuracy deteriorates as the measurement noise increases.
\begin{table}[t]
\centering
\caption{Monte Carlo simulation results for the logistic differential equation
$x' = r x (1-x/K)$ with $r=2$ and $K=4$. The governing equation is identified using MATLAB's built-in LASSO solver with
$M=1000$ Monte Carlo simulations and a normalized monomial library.
The table lists the true coefficients $\hat{\omega}_i$ of the monomial basis,
the Monte Carlo averages of the identified coefficients, and the average
relative error (ARE) for each noise level $\sigma_0$.}
\label{tab:LASSO-logistic-monomial}
\begin{tabular}{lcccccccccc}
\toprule
& $1$ & $x$ & $x^2$ & $x^3$ & $x^4$ & $x^5$ & $x^6$ & $x^7$ & $x^8$ & $x^9$ \\
\midrule
$\hat{\omega}$ (true value)
& 0 & 2 & $-0.5$ & 0 & 0 & 0 & 0 & 0 & 0 & 0 \\
\midrule

\multicolumn{11}{c}{$\sigma_0 = 0\% \quad \mathrm{ARE} = 0\%$} \\
$\displaystyle \frac{1}{M} \sum_{i=1}^M \omega^{(i)}$
& 0 & 2 & $-0.5$ & $0$ & 0 & 0 & 0 & 0 & 0 & 0 \\
\midrule

\multicolumn{11}{c}{$\sigma_0 = 1\% \quad \mathrm{ARE} = 2.12\%$} \\
$\displaystyle \frac{1}{M} \sum_{i=1}^M \omega^{(i)}$
& 0 & 2.0010 & $-0.5013$ & 0.0003 & 0 & 0 & 0 & 0 & 0 & 0 \\
\midrule

\multicolumn{11}{c}{$\sigma_0 = 2\% \quad \mathrm{ARE} = 4.23\%$} \\
$\displaystyle \frac{1}{M} \sum_{i=1}^M \omega^{(i)}$
& 0 & 2.0040 & $-0.5050$ & 0.0010 & 0 & 0 & 0 & 0 & 0 & 0 \\
\midrule

\multicolumn{11}{c}{$\sigma_0 = 5\% \quad \mathrm{ARE} = 10.50\%$} \\
$\displaystyle \frac{1}{M} \sum_{i=1}^M \omega^{(i)}$
& 0 & 2.0236 & $-0.5300$ & 0.0062 & 0 & 0 & 0 & 0 & 0 & 0 \\
\midrule

\multicolumn{11}{c}{$\sigma_0 = 10\% \quad \mathrm{ARE} = 27.45\%$} \\
$\displaystyle \frac{1}{M} \sum_{i=1}^M \omega^{(i)}$
& 0 & 1.2377 & 0 & $-0.0774$ & 0 & 0 & 0 & 0 & 0 & 0 \\
\bottomrule
\end{tabular}
\end{table}
Next, we apply the LASSO algorithm to the same logistic model to evaluate how $\ell_1$–regularization compares with STLS for model recovery. For each Monte Carlo simulations ($M=1000$), we solve
\[
\omega^{(i)} = \arg\min_{\omega} 
\big\| {x'}(t) - \Phi(x)\,\omega \big\|_2^2 
+ \lambda \|\omega\|_1,
\]
following the LASSO protocol of Section~\ref{model} (MATLAB's \texttt{lasso}, 10-fold cross-validation with the 1-SE rule, and an ordinary least-squares refit of the selected terms \cite{Meinhousen2007}). 
Table~\ref{tab:LASSO-logistic-monomial} summarizes the Monte Carlo results. In the noise-free case, LASSO exactly recovers the logistic structure. For $\sigma_0 = 1\%$ and $2\%$, the dominant linear and quadratic terms remain accurately identified, with only minor perturbations in magnitude and negligible higher-order leakage. At $\sigma_0 = 5\%$, small deviations in the quadratic coefficient become visible, but the correct sparsity pattern is still preserved.

At $\sigma_0 = 10\%$, the recovered model undergoes a structural change: the quadratic term is no longer selected, while a cubic term appears instead. The averaged identified model is given by
\begin{equation}\label{p1}
x' = 1.2377\,x - 0.0774\,x^3 \approx 1.2377\,x\,(1 - \displaystyle\frac{x}{4})\,(1 + \displaystyle \frac{x}{4}).
\end{equation}

\begin{figure}[htbp]
    \centering
    \includegraphics[width=0.75\textwidth]{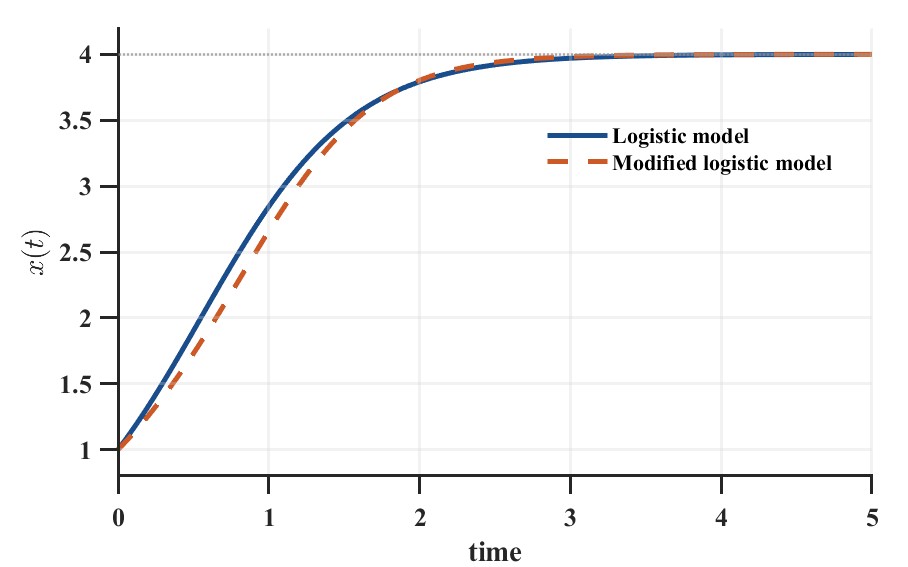}
    \caption{Comparison of the solution of the logistic model $x'=2x(1-x/4)$ with that of the alternative cubic model \eqref{p1} identified by LASSO at $\sigma_0=10\%$. Despite their different governing equations, the two models produce closely matching trajectories over the observation interval.}
    \label{fig:logistic_comparison}
\end{figure}

\begin{figure}[t]
    \centering
    \includegraphics[width=\textwidth]{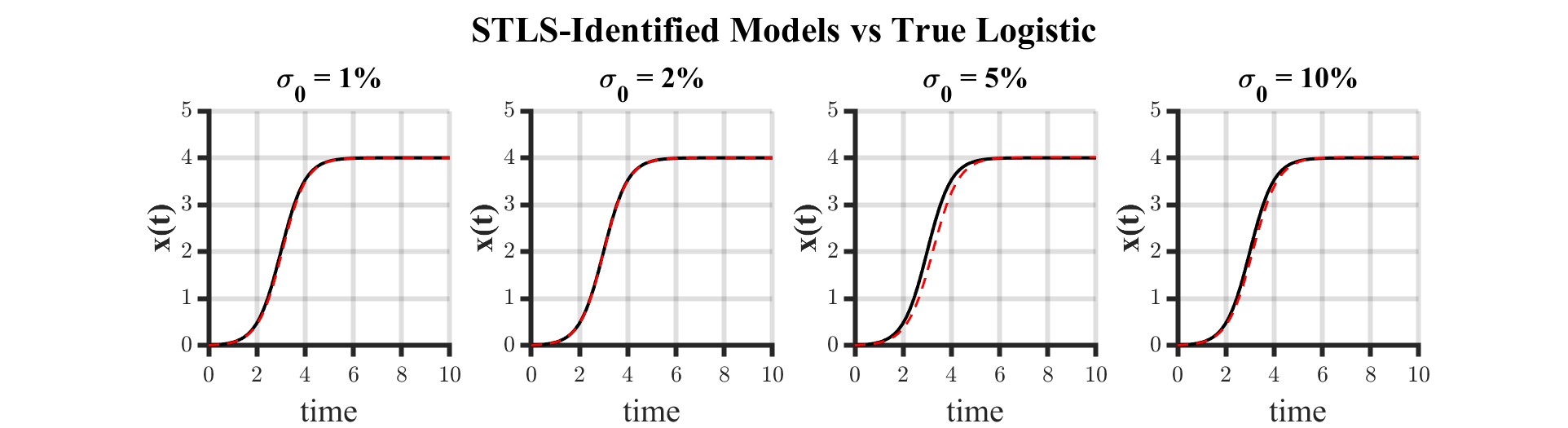}

     \includegraphics[width=\textwidth]{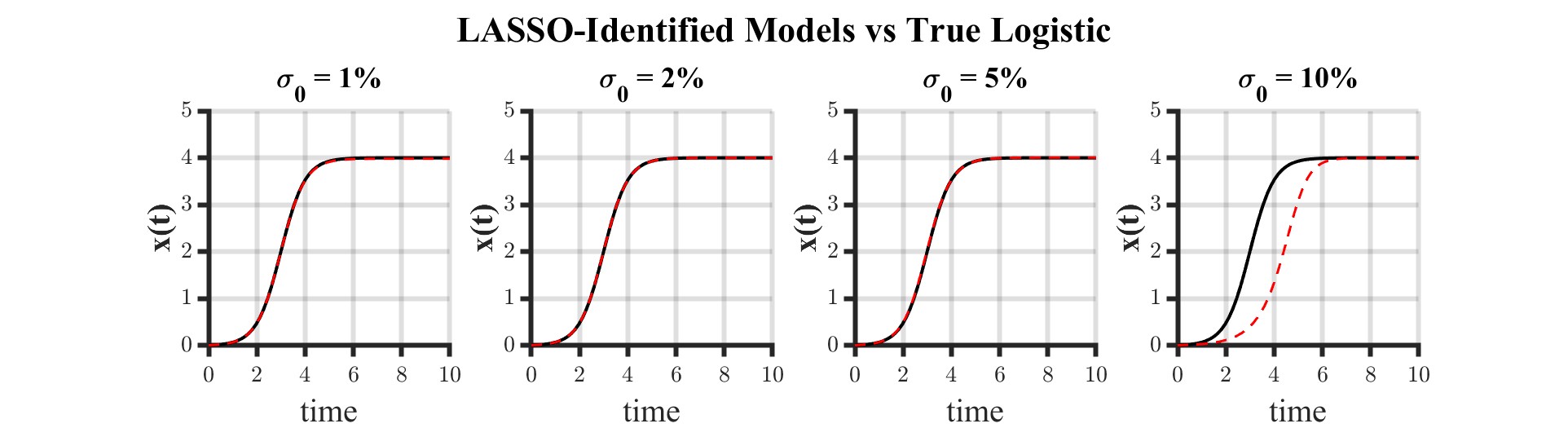}

    \caption{Comparison between the true logistic trajectory and the trajectories
    generated by the STLS-identified models (top) and the LASSO-identified models (bottom) under increasing measurement noise.
    The identified trajectories are evaluated over the extended interval
    $t\in[0,10]$ to assess their behavior beyond the observation window
    $t\in[0,8]$.}
    \label{fig:Ex1-trajectories}
    \end{figure}

Although the identified model \eqref{p1} differs algebraically from the logistic form, its qualitative phase portrait on $x \ge 0$ is the same. Both the recovered model \eqref{p1} and $x' = 2x(1-x/4)$ have an unstable trivial equilibrium and a stable positive equilibrium; for \eqref{p1} the positive equilibrium is $x^\ast=\sqrt{1.2377/0.0774}\approx 3.999$. The two models differ, however, in their linearization at the origin, $x'\approx 1.24\,x$ instead of $2x$, and hence in the early exponential growth rate. Thus, at the highest noise level, LASSO no longer recovers the logistic model but identifies a different model that preserves its qualitative dynamics. As shown in Table~\ref{tab:LASSO-logistic-monomial}, the ARE exceeds the noise level $\sigma_0$ at every nonzero noise level; according to Definition~\ref{def:MR}, LASSO-based recovery is therefore weakly reliable. Figure~\ref{fig:Ex1-trajectories} compares the trajectories generated by the STLS- and LASSO-identified models over the extended interval $t\in[0,10]$ to evaluate their behavior beyond the observation window, and Figure~\ref{fig:logistic_comparison} compares the logistic solution with that of the alternative cubic model \eqref{p1}. Despite their different governing equations, the two models produce closely matching trajectories over the observation interval. However, at higher noise levels, the model recovery algorithms may not be able to distinguish between the two trajectories.

\textbf{Example 2: Linear Oscillator.} Next, we consider the following two-dimensional linear oscillator system
\begin{equation}
\label{eq:linear_oscillator}
\begin{aligned}
x' &= -y \quad x(0) = 1,\\
y' &= x \quad y(0) = 0.
\end{aligned}
\end{equation}
A single trajectory was generated over the time interval
$t\in[0,20]$ using a uniform time step
$\Delta t = 2\times 10^{-3}$, resulting in
$N = 10001$ data points. For each noise level
$\sigma_0\in\{0,1,2,5,10\}\%$, we perform
$M=1000$ Monte Carlo simulations by adding independent
Gaussian noise only in the state measurements
$x(t)$ and $y(t)$, while the exact derivatives
$x'(t)$ and $y'(t)$ are used as the regression targets.
Here the noise scale is $s_j=1$, which equals the amplitude of both state variables.
Both $x'$ and $y'$ are identified using a two--dimensional
monomial library up to total degree $3$,
\[
[1,\;x,\;y,\;x^2,\;xy,\;y^2,\;x^3,\;x^2y,\;xy^2,\;y^3].
\]
As discussed in the previous section, identifying a dynamical system from a single trajectory is generally a nonunique inverse problem. Consequently, multiple polynomial vector fields may reproduce the same observed trajectory. In particular, since $x^2+y^2=1$ along the trajectory $(x(t),y(t))=(\cos t,\sin t)$, the nonlinear system

\begin{equation}
\begin{aligned}
x' &= -yx^2 -y^3 \quad x(0) = 1,\\
y' &= x^3 +xy^2 \quad y(0) = 0.
\end{aligned}
\end{equation}
produces exactly the same trajectory as the linear oscillator \eqref{eq:linear_oscillator}. In the noise-free case, the columns $y$ and $x^2y+y^3$ (and likewise $x$ and $x^3+xy^2$) of the library are identical on the data, so $\Phi$ is rank deficient and the least-squares problem has no unique solution.

For the STLS algorithm, we use a threshold parameter of $\lambda=0.5$ for all noise levels. As presented in Table~\ref{tab:STLS-linear-oscillator-lam05}, in the absence of noise ($\sigma_0=0\%$) STLS identifies a sparse cubic representation that coincides with the parsimonious linear oscillator on the observed trajectory. Because $\Phi$ is rank deficient in this case, which of the equivalent representations STLS returns is determined by the least-squares solver used in the initial fit rather than by the data. Specifically, the identified system is
\[
x'=-x^2y-y^3,\qquad
y'=x^3+xy^2,
\]
which generates exactly the same trajectory as the true linear oscillator because $x^2+y^2=1$ along the observed solution. This illustrates the nonuniqueness of identifying a dynamical
system from a single trajectory in the two-dimensional state
space, even when both state variables are observed, since
different polynomial vector fields can reproduce identical
dynamics along the observed trajectory. For $\sigma_0 = 1\%, 2\%,$ and $5\%$, the identified model becomes a linear combination of two vector fields that agree along the observed trajectory,
\[
x' = w_1(-y) + w_2(-x^2y-y^3), \qquad
y' = w_3x + w_4(x^3+xy^2),
\]
where $w_1+w_2\approx1$ and $w_3+w_4\approx1$. These are averages over realizations; as explained after Proposition~\ref{prop:noise_selection}, they mix realizations in which the cubic terms are retained with realizations in which they are removed by the threshold.
This behavior reflects the structural nonuniqueness of the identified dynamics. Because the linear and cubic vector fields
agree along the observed trajectory, the corresponding basis
functions cannot be uniquely distinguished using the available data. Consequently, STLS distributes the coefficients across these basis functions while preserving the observed dynamics. Thus, the algorithm identifies an alternative representation that reproduces the observed dynamics without necessarily recovering the true governing equations. 

\begin{figure}[H]
\centering
\begin{subfigure}[t]{\textwidth}
    \centering
    \includegraphics[width=\textwidth]{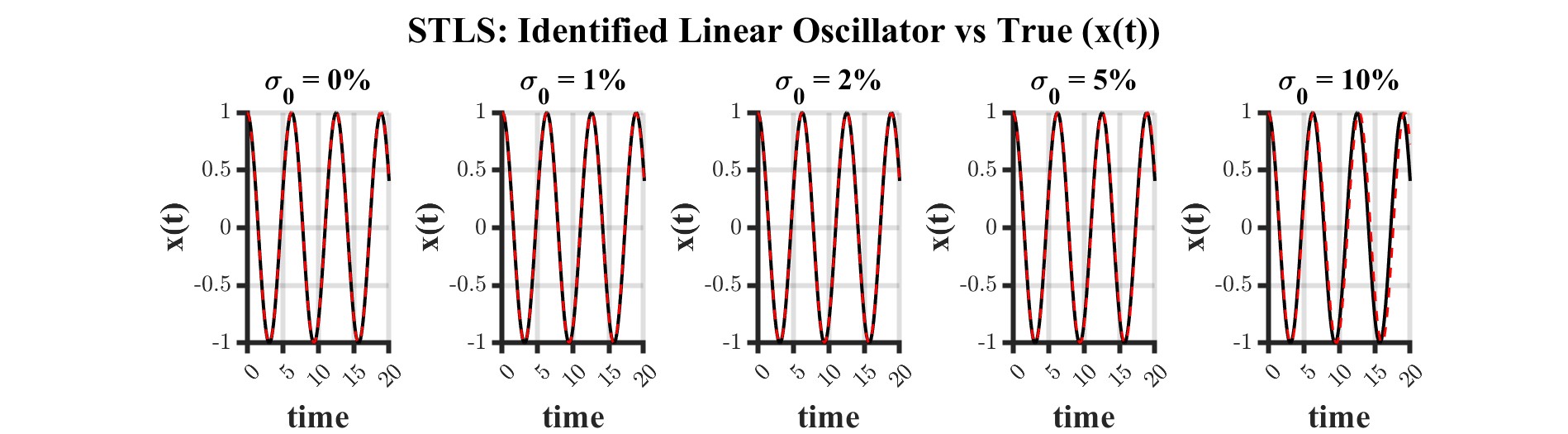}
    \caption{Comparison of the identified STLS model and the true solution for $x(t)$ under increasing noise levels $\sigma_0 \in \{0,1,2,5,10\}\%$.}
\end{subfigure}
\vspace{0.6em}
\begin{subfigure}[t]{\textwidth}
    \centering
    \includegraphics[width=\textwidth]{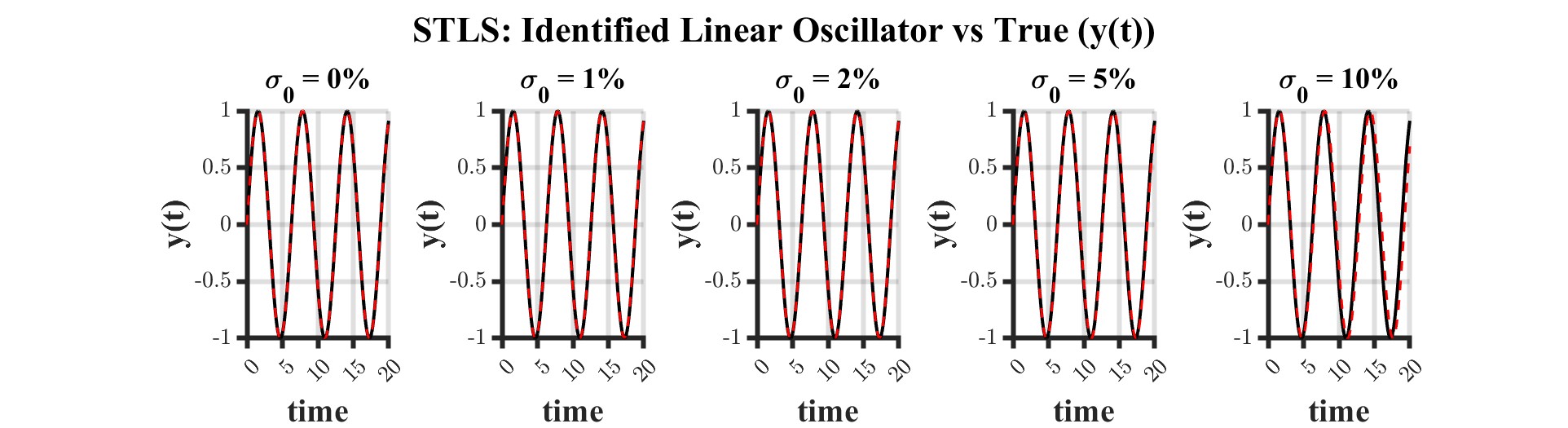}
    \caption{Comparison between the STLS-identified model and the true solution for $y(t)$ under increasing noise levels $\sigma_0\in\{0,1,2,5,10\}\%$.}
\end{subfigure}
\begin{subfigure}[t]{\textwidth}
    \centering
    \includegraphics[width=\textwidth]{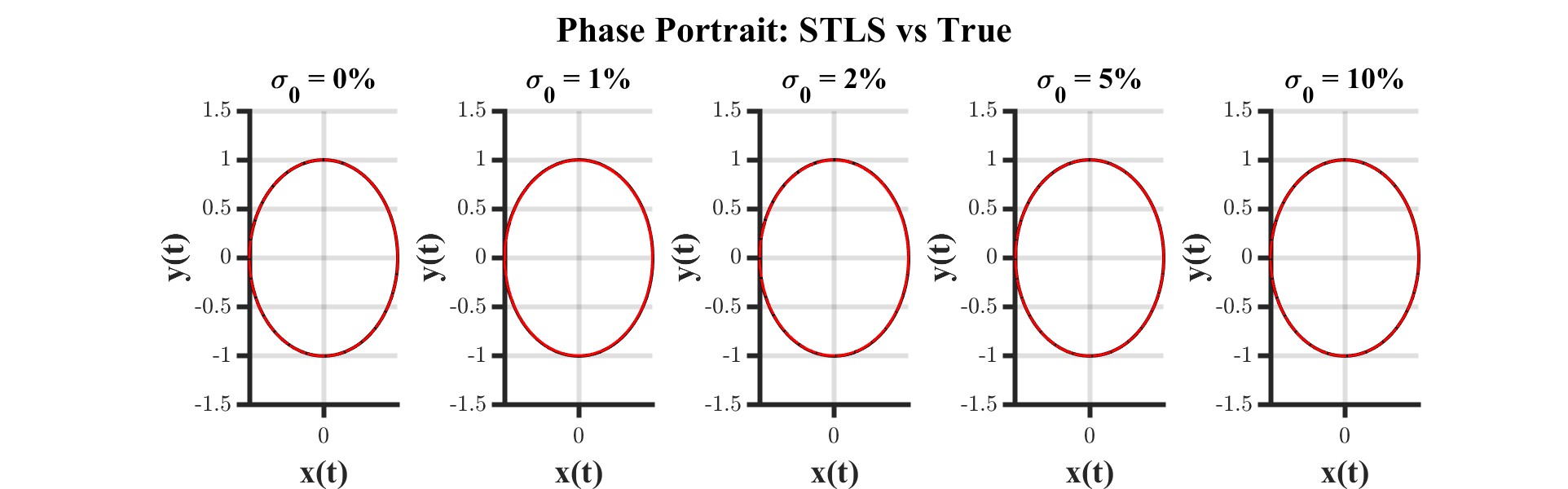}
    \caption{Phase portraits $(x(t),y(t))$ comparing the true trajectory
    (black solid) and the STLS-identified model (red dashed) for increasing
    noise levels $\sigma_0 \in \{0,1,2,5,10\}\%$.}
\end{subfigure}
\caption{Linear oscillator with initial conditions $x(0)=1$ and $y(0)=0$. Comparison between the true solution (black solid) and the STLS-identified model (red dashed) for increasing measurement noise levels. The figure shows the time-series of $x(t)$ and $y(t)$ together with the corresponding phase portraits.}
\label{fig:STLS-linear-oscillator}
\end{figure}

\begin{table}
\centering
\caption{Monte Carlo simulation results for the linear oscillator
$x'=-y$, $y'=x$ with initial conditions $x(0)=1$ and $y(0)=0$.
The governing equations are identified using the STLS algorithm with
threshold parameter $\lambda=0.5$, $M=1000$ Monte Carlo simulations,
and a two--dimensional monomial library up to total degree $3$.
The table reports the true coefficients $\hat{\omega}$ (first 10 basis
functions), the Monte Carlo averages of the identified coefficients,
and the average relative error (ARE) for each noise level $\sigma_0$.}
\label{tab:STLS-linear-oscillator-lam05}
\begin{tabular}{lcccccccccc}
\toprule
 & $1$ & $x$ & $y$ & $x^2$ & $xy$ & $y^2$ & $x^3$ & $x^2y$ & $xy^2$ & $y^3$ \\
\midrule
$\hat{\omega}$ (true, $x'$)
& 0 & 0 & $-1$ & 0 & 0 & 0 & 0 & 0 & 0 & 0 \\
$\hat{\omega}$ (true, $y'$)
& 0 & 1 & 0 & 0 & 0 & 0 & 0 & 0 & 0 & 0 \\
\midrule
\multicolumn{11}{c}{$\sigma_0 = 0\% \quad
\mathrm{ARE}_{x'}=0\%,\;
\mathrm{ARE}_{y'}=0\%$} \\
$\frac{1}{M}\sum_{i=1}^M \omega^{(i)}\;(x')$
& 0 & 0 & $0$ & 0 & 0 & 0 & 0 & -1 & 0 & -1 \\
$\frac{1}{M}\sum_{i=1}^M \omega^{(i)}\;(y')$
& 0 & 0 & 0 & 0 & 0 & 0 & 1 & 0 & 1 & 0 \\
\midrule
\multicolumn{11}{c}{$\sigma_0 = 1\% \quad
\mathrm{ARE}_{x'}=1.23\%,\;
\mathrm{ARE}_{y'}=1.27\%$} \\
$\frac{1}{M}\sum_{i=1}^M \omega^{(i)}\;(x')$
& 0 & 0 & $-1.2029$ & 0 & 0 & 0 & 0 & 0.2030 & 0 & 0.2030 \\
$\frac{1}{M}\sum_{i=1}^M \omega^{(i)}\;(y')$
& 0 & 1.1948 & 0 & 0 & 0 & 0 & $-0.1949$ & 0 & $-0.1949$ & 0 \\
\midrule
\multicolumn{11}{c}{$\sigma_0 = 2\% \quad
\mathrm{ARE}_{x'}=2.53\%,\;
\mathrm{ARE}_{y'}=2.58\%$} \\
$\frac{1}{M}\sum_{i=1}^M \omega^{(i)}\;(x')$
& 0 & 0 & $-1.1625$ & 0 & 0 & 0 & 0 & 0.1630 & 0 & 0.1629 \\
$\frac{1}{M}\sum_{i=1}^M \omega^{(i)}\;(y')$
& 0 & 1.1621 & 0 & 0 & 0 & 0 & $-0.1625$ & 0 & $-0.1626$ & 0 \\
\midrule
\multicolumn{11}{c}{$\sigma_0 = 5\% \quad
\mathrm{ARE}_{x'}=6.91\%,\;
\mathrm{ARE}_{y'}=7.02\%$} \\
$\frac{1}{M}\sum_{i=1}^M \omega^{(i)}\;(x')$
& 0 & 0 & $-1.0150$ & 0 & 0 & 0 & 0 & 0.0197 & 0 & 0.0196 \\
$\frac{1}{M}\sum_{i=1}^M \omega^{(i)}\;(y')$
& 0 & 1.0169 & 0 & 0 & 0 & 0 & $-0.0217$ & 0 & $-0.0217$ & 0 \\
\midrule
\multicolumn{11}{c}{$\sigma_0 = 10\% \quad
\mathrm{ARE}_{x'}=13.88\%,\;
\mathrm{ARE}_{y'}=14.12\%$} \\
$\frac{1}{M}\sum_{i=1}^M \omega^{(i)}\;(x')$
& 0 & 0 & $-0.9808$ & 0 & 0 & 0 & 0 & 0 & 0 & 0 \\
$\frac{1}{M}\sum_{i=1}^M \omega^{(i)}\;(y')$
& 0 & 0.9800 & 0 & 0 & 0 & 0 & 0 & 0 & 0 & 0 \\
\bottomrule
\end{tabular}
\end{table}
Figure~\ref{fig:STLS-linear-oscillator} shows the trajectories of the STLS-identified dynamical systems together with the corresponding phase portraits. Despite the presence of the additional terms, the identified trajectories remain close to the true solution over the interval $t\in[0,20]$. However, the average relative errors exceed the corresponding noise levels, so by Definition~\ref{def:MR} STLS recovery is only weakly reliable. At the highest noise level ($\sigma_0=10\%$), STLS recovers the parsimonious linear oscillator with coefficients close to those of the true system. To assess the sensitivity of STLS to the threshold parameter, we repeated the experiment with the smaller threshold $\lambda=0.08$. The corresponding results are reported in Appendix~\ref{app:sensitivity} (Table~\ref{tab:STLS-linear-oscillator-lam008}). This choice produces slightly smaller average relative errors but does not recover the parsimonious linear oscillator at any noise level, including the noise-free case. Instead, for every $\sigma_0>0$ it returns the mixed model $x'\approx-1.5y+0.5(x^2y+y^3)$, $y'\approx1.5x-0.5(x^3+xy^2)$, which LASSO also selects (see below). Proposition~\ref{prop:noise_selection} explains why.

\begin{figure}[H]
\centering
\begin{subfigure}[t]{\textwidth}
    \centering
    \includegraphics[width=\textwidth]{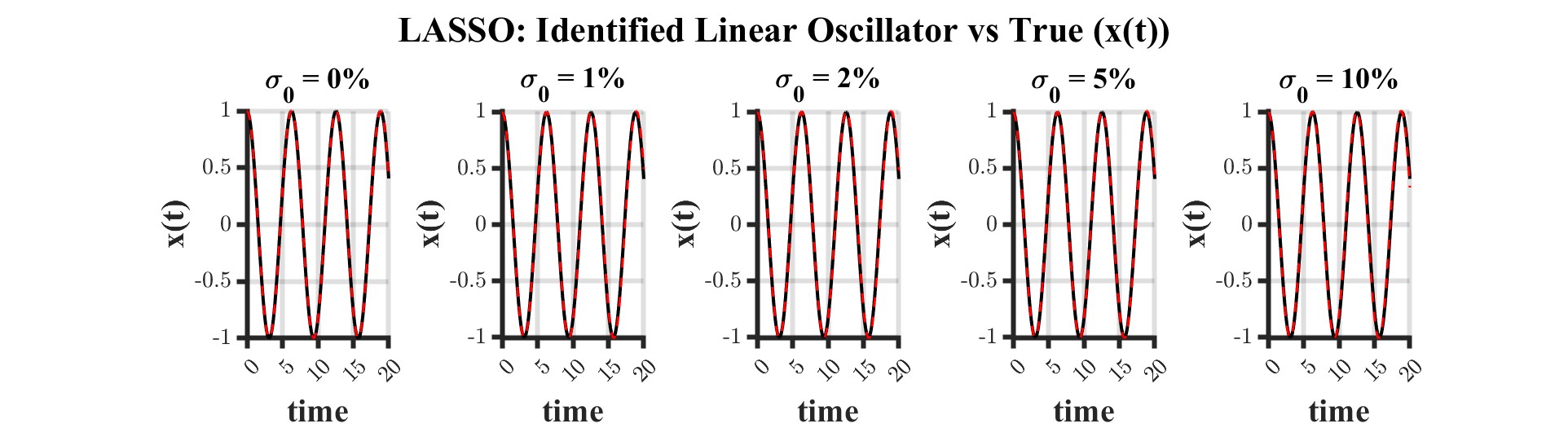}
    \caption{Comparison between the LASSO-identified model and the true solution for $x(t)$ under increasing noise levels $\sigma_0\in\{0,1,2,5,10\}\%$.}
\end{subfigure}

\vspace{0.6em}

\begin{subfigure}[t]{\textwidth}
    \centering
    \includegraphics[width=\textwidth]{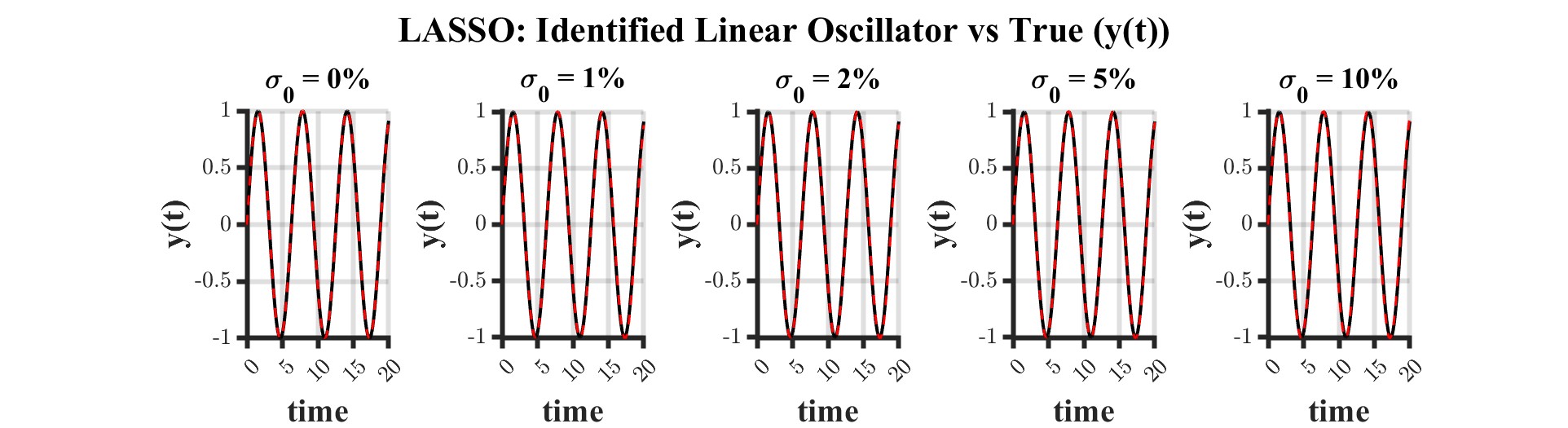}
    \caption{Comparison between the LASSO-identified model and the true solution for $y(t)$ under increasing noise levels $\sigma_0\in\{0,1,2,5,10\}\%$.}
\end{subfigure}

\vspace{0.6em}

\begin{subfigure}[t]{\textwidth}
    \centering
    \includegraphics[width=\textwidth]{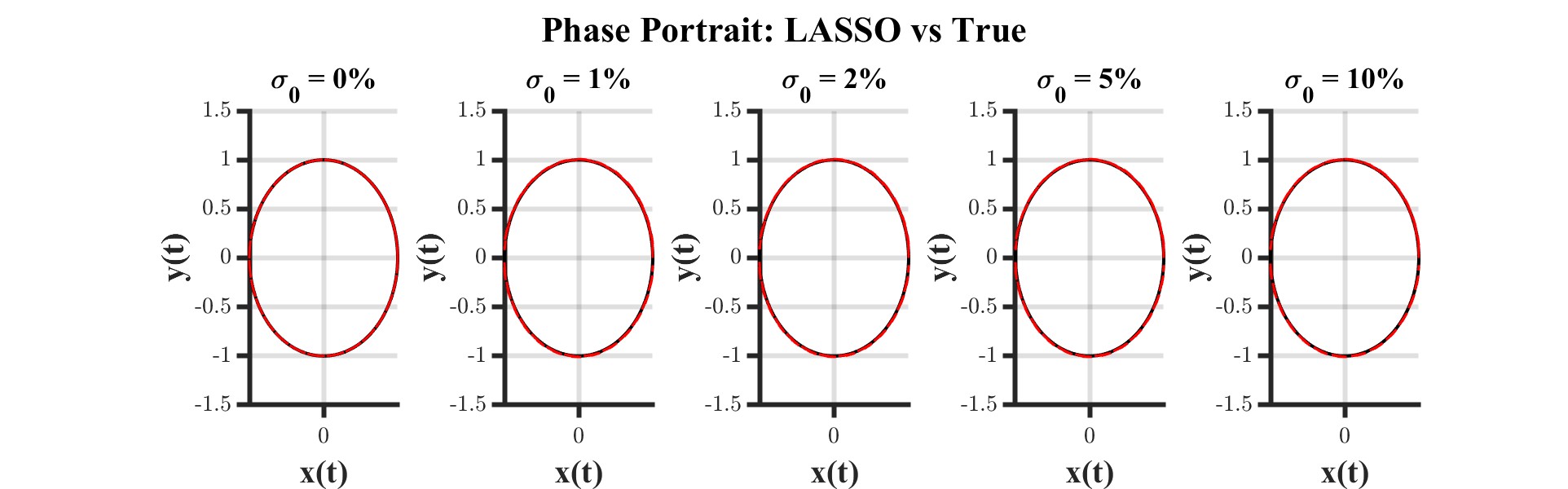}
    \caption{Phase portraits $(x(t),y(t))$ comparing the true trajectory
    (black solid) and the LASSO-identified model (red dashed) for increasing
    noise levels $\sigma_0 \in \{0,1,2,5,10\}\%$.}
\end{subfigure}
\caption{Linear oscillator with initial conditions $x(0)=1$ and $y(0)=0$. Comparison between the true solution (black solid) and the LASSO-identified model (red dashed) for increasing measurement noise levels. The figure shows the time-series of $x(t)$ and $y(t)$ together with the corresponding phase portraits.}
\label{fig:LASSO-linear-oscillator}
\end{figure}

Figure~\ref{fig:LASSO-linear-oscillator} shows the trajectories of the
LASSO-identified dynamical systems together with the corresponding phase
portraits. Table~\ref{tab:LASSO-linear-oscillator-deg3} summarizes the
Monte Carlo results obtained using the LASSO algorithm.
In the absence of noise ($\sigma_0=0\%$), LASSO exactly recovers the parsimonious linear oscillator with zero average relative error (ARE). In contrast to STLS, which identifies a dynamically equivalent cubic representation in the noise-free case, LASSO recovers the parsimonious linear model directly.

\begin{table}
\centering
\caption{Monte Carlo simulation results for the linear oscillator system
$x'=-y$, $y'=x$ with initial conditions $x(0)=1$ and $y(0)=0$.
The governing equations are identified using the LASSO algorithm with
$M=1000$ Monte Carlo simulations and a two-dimensional monomial library up to total
degree $3$. The table lists the true coefficients $\hat{\omega}$ (first 10 basis
functions), the Monte Carlo averages of the identified coefficients, and the
average relative error (ARE) for each noise level $\sigma_0$.}
\label{tab:LASSO-linear-oscillator-deg3}
\small
\setlength{\tabcolsep}{3.5pt}
\begin{tabular}{lcccccccccc}
\toprule
 & $1$ & $x$ & $y$ & $x^2$ & $xy$ & $y^2$ & $x^3$ & $x^2y$ & $xy^2$ & $y^3$ \\
\midrule
$\hat{\omega}$ (true, $x'$)
& 0 & 0 & $-1$ & 0 & 0 & 0 & 0 & 0 & 0 & 0 \\
$\hat{\omega}$ (true, $y'$)
& 0 & 1 & 0 & 0 & 0 & 0 & 0 & 0 & 0 & 0 \\
\midrule
\multicolumn{11}{c}{$\sigma_0 = 0\% \quad
\mathrm{ARE}_{x'}=0\%,\;
\mathrm{ARE}_{y'}=0\%$} \\
$\frac{1}{M}\sum_{i=1}^M \omega^{(i)}\;(x')$
& 0 & 0 & $-1$ & 0 & 0 & 0 & 0 & 0 & 0 & 0 \\
$\frac{1}{M}\sum_{i=1}^M \omega^{(i)}\;(y')$
& 0 & $1$ & 0 & 0 & 0 & 0 & 0 & 0 & 0 & 0 \\
\midrule
\multicolumn{11}{c}{$\sigma_0 = 1\% \quad
\mathrm{ARE}_{x'}=1.02\%,\;
\mathrm{ARE}_{y'}=0.99\%$} \\
$\frac{1}{M}\sum_{i=1}^M \omega^{(i)}\;(x')$
& 0 & $-0.0005$ & $-1.4998$ & 0 & 0 & 0 & $0.0005$ & $0.4997$ & $0.0005$ & $0.4997$ \\
$\frac{1}{M}\sum_{i=1}^M \omega^{(i)}\;(y')$
& 0 & $1.4891$ & 0 & 0 & 0 & 0 & $-0.4890$ & 0 & $-0.4890$ & 0 \\
\midrule
\multicolumn{11}{c}{$\sigma_0 = 2\% \quad
\mathrm{ARE}_{x'}=2.04\%,\;
\mathrm{ARE}_{y'}=1.96\%$} \\
$\frac{1}{M}\sum_{i=1}^M \omega^{(i)}\;(x')$
& 0 & $-0.0002$ & $-1.4990$ & 0 & 0 & 0 & $0.0001$ & $0.4985$ & $0.0003$ & $0.4986$ \\
$\frac{1}{M}\sum_{i=1}^M \omega^{(i)}\;(y')$
& 0 & $1.4988$ & 0 & 0 & 0 & $-0.0001$ & $-0.4985$ & 0 & $-0.4984$ & 0 \\
\midrule
\multicolumn{11}{c}{$\sigma_0 = 5\% \quad
\mathrm{ARE}_{x'}=5.12\%,\;
\mathrm{ARE}_{y'}=4.94\%$} \\
$\frac{1}{M}\sum_{i=1}^M \omega^{(i)}\;(x')$
& 0 & $-0.0001$ & $-1.4937$ & $-0.0001$ & $0.0001$ & $0.0001$
& $-0.0004$ & $0.4914$ & $0.0007$ & $0.4914$ \\
$\frac{1}{M}\sum_{i=1}^M \omega^{(i)}\;(y')$
& 0 & $1.4941$ & $0.0001$ & 0 & $0.0002$ & $-0.0001$
& $-0.4918$ & $-0.0001$ & $-0.4910$ & $0.0001$ \\
\midrule
\multicolumn{11}{c}{$\sigma_0 = 10\% \quad
\mathrm{ARE}_{x'}=10.40\%,\;
\mathrm{ARE}_{y'}=10.05\%$} \\
$\frac{1}{M}\sum_{i=1}^M \omega^{(i)}\;(x')$
& 0 & $-0.0002$ & $-1.4742$ & $-0.0003$ & $0.0005$ & $0.0002$
& $-0.0010$ & $0.4661$ & $0.0012$ & $0.4665$ \\
$\frac{1}{M}\sum_{i=1}^M \omega^{(i)}\;(y')$
& 0 & $1.4755$ & $0.0003$ & 0 & $0.0007$ & $0.0001$
& $-0.4677$ & $-0.0001$ & $-0.4649$ & $0.0005$ \\
\bottomrule
\end{tabular}
\end{table}
For $\sigma_0=1\%,2\%,5\%,$ and $10\%$, LASSO identifies both the linear terms and their dynamically equivalent cubic counterparts.

For example, at $\sigma_0=1\%$, the identified system is
\[
\begin{aligned}
x'&=-0.0005x-1.4998y+0.0005x^3+0.4997x^2y
     +0.0005xy^2+0.4997y^3,\\
y'&=1.4891x-0.4890x^3-0.4890xy^2.
\end{aligned}
\]
Using the identities
\[
x^3+xy^2=(x^2+y^2)x,
\qquad
x^2y+y^3=(x^2+y^2)y,
\]
the first equation becomes
\[
\begin{aligned}
x'
&=-0.0005x-1.4998y
  +0.4997(x^2y+y^3)
  +0.0005(x^3+xy^2)\\
&=-0.0005x-1.4998y
  +0.4997(x^2+y^2)y
  +0.0005(x^2+y^2)x.
\end{aligned}
\]
Since the exact solution satisfies $x^2+y^2=1$,
\[
\begin{aligned}
x'
&=-0.0005x-1.4998y
  +0.4997y
  +0.0005x\\
&=-1.0001y.
\end{aligned}
\]
Similarly,
\[
\begin{aligned}
y'
&=1.4891x-0.4890(x^3+xy^2)\\
&=1.4891x-0.4890(x^2+y^2)x\\
&=1.4891x-0.4890x\\
&=1.0001x.
\end{aligned}
\]
Thus, the recovered system reduces to a scaled version of the true oscillator,
\[
x'=-1.0001y,\qquad
y'=1.0001x,
\]
which differs from the original system only by coefficient errors of order $10^{-4}$.
\begin{proposition}\label{prop:equivalence}
Consider an identified system of the form
\[
\begin{aligned}
x'&=a_1x+a_2y+a_3x^2+a_4xy+a_5y^2
+a_6x^3+a_7x^2y+a_8xy^2+a_9y^3,\\
y'&=b_1x+b_2y+b_3x^2+b_4xy+b_5y^2
+b_6x^3+b_7x^2y+b_8xy^2+b_9y^3,
\end{aligned}
\]
where the observed trajectory satisfies
\[
x^2+y^2=1.
\]
Then
\[
\begin{aligned}
x'
=&(a_1+a_6)x+(a_2+a_7)y
+a_3x^2+a_4xy+a_5y^2\\
&+(a_8-a_6)xy^2
+(a_9-a_7)y^3,
\end{aligned}
\]
and
\[
\begin{aligned}
y'
=&(b_1+b_8)x+b_2y
+b_3x^2+b_4xy+b_5y^2\\
&+(b_6-b_8)x^3
+b_7x^2y
+b_9y^3.
\end{aligned}
\]
Thus, on the invariant manifold $x^2+y^2=1$, the identified system differs from the corresponding linear vector field only through the unmatched coefficients
\[
a_3,\ldots,a_5,\;
b_3,\ldots,b_5,\;
a_8-a_6,\;
a_9-a_7,\;
b_6-b_8.
\]
\end{proposition}
\begin{proof}
Using the identities
\[
x^3+xy^2=(x^2+y^2)x,
\qquad
x^2y+y^3=(x^2+y^2)y,
\]
we write
\[
a_6x^3+a_8xy^2
=a_6(x^3+xy^2)
+(a_8-a_6)xy^2,
\]
and
\[
a_7x^2y+a_9y^3
=a_7(x^2y+y^3)
+(a_9-a_7)y^3.
\]
Since
\[
x^2+y^2=1,
\]
it follows that
\[
x^3+xy^2=x,
\qquad
x^2y+y^3=y.
\]
Hence,
\[
\begin{aligned}
x'
=&(a_1+a_6)x+(a_2+a_7)y
+a_3x^2+a_4xy+a_5y^2\\
&+(a_8-a_6)xy^2
+(a_9-a_7)y^3.
\end{aligned}
\]
Similarly,
\[
b_6x^3+b_8xy^2
=b_8(x^3+xy^2)
+(b_6-b_8)x^3,
\]
which gives
\[
\begin{aligned}
y'
=&(b_1+b_8)x+b_2y
+b_3x^2+b_4xy+b_5y^2\\
&+(b_6-b_8)x^3
+b_7x^2y
+b_9y^3.
\end{aligned}
\]
Therefore, on the invariant manifold $x^2+y^2=1$, the identified vector field reduces to the corresponding linear vector field plus residual terms determined solely by the unmatched coefficients.
\end{proof}
The same simplification applies to the models identified at $\sigma_0=2\%,5\%,$ and $10\%$. 
For example, applying Proposition~\ref{prop:equivalence} to the identified model at $\sigma_0=2\%$ yields
\[
x'=-1.0005y+\mathcal{O}(10^{-4}),
\qquad
y'=1.0004x+\mathcal{O}(10^{-4}).
\]
The identified systems corresponding to $\sigma_0=2\%,5\%,$ and $10\%$ satisfy the hypotheses of Proposition~\ref{prop:equivalence}. In each case, the unmatched coefficients are of magnitude at most $\mathcal{O}(10^{-3})$, so the remaining nonlinear terms constitute only small perturbations of the recovered linear dynamics. Consequently, for all noise levels considered, the identified systems are accurate approximations of the true harmonic oscillator \emph{on the observed orbit}, with deviations determined by the unmatched coefficients. Note that LASSO attains $\mathrm{ARE}\approx\sigma_0$, which is lower than the value $\mathrm{ARE}^\star\approx\sqrt{2}\,\sigma_0$ obtained with the true coefficients (Remark~\ref{rem:ARE}). In this example, the identified non-parsimonious model fits the noisy data better than the true model.

\textbf{Example 3: Predator--Prey.} We next consider the nonlinear predator--prey system
\[
\begin{aligned}
x' &= x - xy, \quad x(0) = 1.2,\\
y' &= xy - y, \quad y(0) = 0.8.
\end{aligned}
\]
Synthetic time-series data were generated by numerically solving the system over the time interval $t\in[0,50]$ using a uniform time step of $\Delta t=2\times10^{-3}$, resulting in $N=25,\!001$ data points. For each noise level $\sigma_0\in\{0,1,2,5,10\}\%$, we performed $M=1000$ Monte Carlo simulations by adding independent Gaussian noise to the state variables, while the time derivatives were computed from the exact governing equations. Both STLS and LASSO were applied using a two-dimensional monomial library containing all monomials up to total degree three.

Table~\ref{tab:STLS-predator-prey-deg3-lam005} summarizes the results obtained using STLS with threshold $\lambda=0.05$. For the noise-free case ($\sigma_0=0\%$), the algorithm exactly recovers the predator--prey system, with only the coefficients corresponding to the terms $x$, $y$, and $xy$ identified as nonzero. The average relative error is essentially zero for both state variables, demonstrating exact recovery of the governing equations. For $\sigma_0=1\%$, the average relative errors are only $4.08\%$ for $x'$ and $4.03\%$ for $y'$. However, the averaged coefficient vectors contain several nonzero terms that are absent from the true system.

As in Example~2, the observed trajectory is confined to a one-dimensional set.
The predator--prey system conserves $H(x,y)=x-\ln x+y-\ln y$, so every data
point lies on the closed level curve
$\Gamma=\{(x,y): H(x,y)=c\}$, $c=H(1.2,0.8)$, which the solution traverses
repeatedly. In Example~2 the corresponding curve was the circle $x^2+y^2=1$,
the zero set of a polynomial, so the library contained an exact linear
dependence on the data. In this example, no nonzero polynomial vanishes identically on
$\Gamma$, and no exact dependence occurs. Nevertheless, $\Gamma$ is a smooth
oval, and a cubic curve can follow it closely. A cubic whose zero set nearly coincides with
$\Gamma$ is small at every data point without being identically zero there.

To see how this affects the regression, write the data points as
$(x_k,y_k)=(x(t_k),y(t_k))$, $k=1,\dots,N$, so that
$\Phi_{kj}=\phi_j(x_k,y_k)$, where $\phi_1,\dots,\phi_{10}$ are the monomials
$1,x,y,x^2,xy,y^2,x^3,x^2y,xy^2,y^3$. Every coefficient vector
$v\in\mathbb{R}^{10}$ defines a cubic $p_v(x,y)=\sum_{j=1}^{10}v_j\phi_j(x,y)$,
and
\[
(\Phi v)_k=p_v(x_k,y_k),\qquad k=1,\dots,N .
\]
Thus $\|\Phi v\|_2$ measures how large the cubic $p_v$ is along the trajectory.
A cubic that nearly vanishes on $\Gamma$ corresponds to a vector $v$ with
$\|\Phi v\|_2$ small, that is, to a combination of the columns of $\Phi$ that
nearly cancels. This near-dependence is quantified by the singular values
$s_{\max}\ge\dots\ge s_{\min}>0$ of $\Phi$ (the square roots of the
eigenvalues of $\Phi^\top\Phi$) and the corresponding right singular vectors.
Over all unit vectors $v$, the quantity $\|\Phi v\|_2$ ranges from $s_{\min}$,
attained at $v_{\min}$, to $s_{\max}=\|\Phi\|_2$, attained at $v_{\max}$. Hence
\[
\min_{\|v\|_2=1}\frac{\|\Phi v\|_2}{\|\Phi\|_2}
=\frac{s_{\min}}{s_{\max}}=\frac{1}{\operatorname{cond}(\Phi)} .
\]
For the cubic library in this example, ($\sigma_0 =1\%$) MATLAB computes the condition number as, $\operatorname{cond}(\Phi)=5.762\times10^{6}$. The cubic
$p_{v_{\min}}$ therefore has a unit-norm coefficient vector, yet its values
along the trajectory are about $1.7\times10^{-7}$ times those of
$p_{v_{\max}}$; its zero set is a cubic approximation of $\Gamma$.

Because $\Phi$ has full column rank, the least-squares problem
$\min_\omega\|\Phi\omega-z\|_2$ has a unique solution, and with noise-free data
this solution is the true coefficient vector $\hat\omega$. This uniqueness is,
however, fragile in the direction $v_{\min}$. For any $t\in\mathbb{R}$,
\[
\big\|\Phi(\hat\omega+t\,v_{\min})-z\big\|_2
\;\le\;\|\Phi\hat\omega-z\|_2+|t|\,s_{\min},
\]
so changing the coefficients by $|t|$ along $v_{\min}$ changes the fitted
derivatives by at most $|t|\,s_{\min}$, whereas the same change along $v_{\max}$
changes them by $|t|\,s_{\max}$, about $5.8\times10^{6}$ times more. In terms of
the model, moving along $v_{\min}$ adds the multiple $t\,p_{v_{\min}}$ to the
identified vector field, and since $p_{v_{\min}}\approx0$ on $\Gamma$, the vector
field on the data is almost unchanged. The data therefore determine the vector
field along $\Gamma$ reliably but barely constrain the coefficients along
$v_{\min}$: the coefficients are identifiable in principle, but not in practice.

\begin{table}
\centering
\caption{Monte Carlo simulation results for the predator--prey system
$x' = x-xy$, $y' = xy-y$ with initial conditions $x(0)=1.2$ and $y(0)=0.8$.
The optimization problem is solved using the STLS algorithm with
$\lambda = 0.05$, $M=1000$ Monte Carlo simulations, and a two-dimensional monomial library
up to total degree $3$. The table lists the true coefficients
$\hat{\omega}_i$, the Monte Carlo averages of the identified coefficients,
and the average relative error (ARE) for each noise level $\sigma_0$.}
\label{tab:STLS-predator-prey-deg3-lam005}
\small
\setlength{\tabcolsep}{4pt}
\begin{tabular}{lcccccccccc}
\toprule
 & $1$ & $x$ & $y$ & $x^2$ & $xy$ & $y^2$ & $x^3$ & $x^2y$ & $xy^2$ & $y^3$ \\
\midrule
$\hat{\omega}$ (true, $x'$)
& 0 & 1 & 0 & 0 & $-1$ & 0 & 0 & 0 & 0 & 0 \\
$\hat{\omega}$ (true, $y'$)
& 0 & 0 & $-1$ & 0 & 1 & 0 & 0 & 0 & 0 & 0 \\
\midrule

\multicolumn{11}{c}{$\sigma_0 = 0\% \quad
\mathrm{ARE}_{x'} = 0\%, \;
\mathrm{ARE}_{y'} = 0\%$} \\
$\frac{1}{M}\sum \omega^{(i)} \;(x')$
& 0 & 1 & 0 & 0 & $-1$ & 0 & 0 & 0 & 0 & 0 \\
$\frac{1}{M}\sum \omega^{(i)} \;(y')$
& 0 & 0 & $-1$ & 0 & 1 & 0 & 0 & 0 & 0 & 0 \\
\midrule

\multicolumn{11}{c}{$\sigma_0 = 1\% \quad
\mathrm{ARE}_{x'} = 4.08\%, \;
\mathrm{ARE}_{y'} = 4.03\%$} \\
$\frac{1}{M}\sum \omega^{(i)} \;(x')$
& $-9.7774$ & $10.8511$ & $19.7498$ & $-4.8510$ & $-10.7293$ & $-14.8776$
& $-0.0124$ & $4.8172$ & $-0.0131$ & $4.8513$ \\
$\frac{1}{M}\sum \omega^{(i)} \;(y')$
& $9.8278$ & $-19.9210$ & $-10.8248$ & $15.0372$ & $10.7448$ & $4.8115$
& $-4.9118$ & $0.0441$ & $-4.8568$ & $0.0399$ \\
\midrule

\multicolumn{11}{c}{$\sigma_0 = 2\% \quad
\mathrm{ARE}_{x'} = 7.80\%, \;
\mathrm{ARE}_{y'} = 7.69\%$} \\
$\frac{1}{M}\sum \omega^{(i)} \;(x')$
& $-11.0503$ & $12.1275$ & $22.3733$ & $-5.4946$ & $-12.0035$ & $-16.8832$
& $-0.0139$ & $5.4634$ & $-0.0160$ & $5.5066$ \\
$\frac{1}{M}\sum \omega^{(i)} \;(y')$
& $11.0777$ & $-22.5136$ & $-12.0661$ & $17.0225$ & $12.0018$ & $5.4305$
& $-5.5612$ & $0.0474$ & $-5.4950$ & $0.0462$ \\
\midrule

\multicolumn{11}{c}{$\sigma_0 = 5\% \quad
\mathrm{ARE}_{x'} = 19.64\%, \;
\mathrm{ARE}_{y'} = 19.41\%$} \\
$\frac{1}{M}\sum \omega^{(i)} \;(x')$
& $-9.5396$ & $10.5703$ & $19.5460$ & $-4.8358$ & $-10.4325$ & $-14.9175$
& $-0.0034$ & $4.7887$ & $-0.0310$ & $4.8643$ \\
$\frac{1}{M}\sum \omega^{(i)} \;(y')$
& $9.5916$ & $-19.7448$ & $-10.5238$ & $15.0834$ & $10.4913$ & $4.7559$
& $-4.9158$ & $0.0283$ & $-4.8155$ & $0.0392$ \\
\midrule

\multicolumn{11}{c}{$\sigma_0 = 10\% \quad
\mathrm{ARE}_{x'} = 39.93\%, \;
\mathrm{ARE}_{y'} = 39.60\%$} \\
$\frac{1}{M}\sum \omega^{(i)} \;(x')$
& $-5.2430$ & $6.1643$ & $11.1550$ & $-2.8402$ & $-6.0670$ & $-8.7887$
& $0.0067$ & $2.7947$ & $-0.0269$ & $2.8538$ \\
$\frac{1}{M}\sum \omega^{(i)} \;(y')$
& $5.3020$ & $-11.3428$ & $-6.1523$ & $8.9380$ & $6.1330$ & $2.7902$
& $-2.8919$ & $0.0048$ & $-2.8057$ & $0.0145$ \\
\bottomrule
\end{tabular}
\end{table}

This behavior reflects the nonuniqueness of dynamical system identification from a single trajectory: multiple polynomial vector fields can reproduce the observed trajectory while possessing different coefficient representations. Moreover, the coefficient values reported in Table~\ref{tab:STLS-predator-prey-deg3-lam005} are averages over the $M=1000$ Monte Carlo simulations. Therefore, the presence of a nonzero averaged coefficient does not imply that the corresponding monomial was selected in every realization. Since the support identified by STLS may vary from one noisy realization to another, averaging these realization-dependent coefficient vectors can produce nonzero entries across several correlated monomials. Consequently, accurate trajectory reconstruction does not necessarily imply accurate recovery of the underlying governing equations. 

As the noise level increases, the ambiguity among the correlated library functions becomes more pronounced. At $\sigma_0=2\%$, the average relative errors increase to approximately $7.8\%$ for both equations. At $\sigma_0=5\%$, they increase to approximately $19.6\%$ for $x'$ and $19.4\%$ for $y'$, while at $\sigma_0=10\%$ they reach approximately $40\%$ for both equations. These results indicate that increasing measurement noise reduces the accuracy of vector field reconstruction and increases the variability of the terms selected across Monte Carlo simulations.
\begin{figure}
\centering
\begin{subfigure}[t]{\textwidth}
    \centering
    \includegraphics[width=1.1\textwidth]{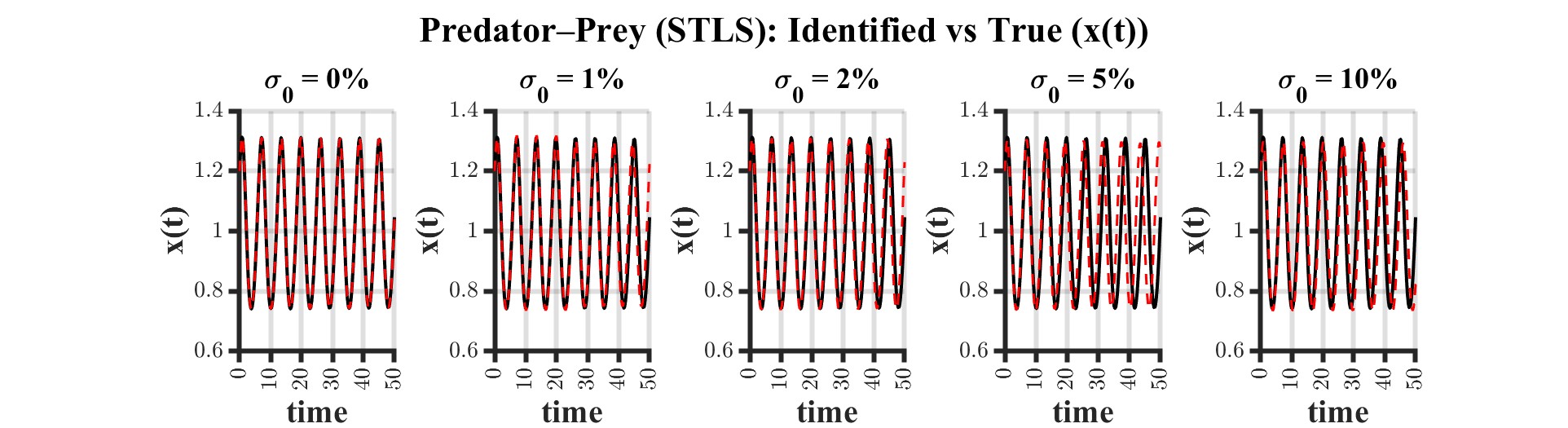} 
    \caption{Identified STLS model vs. true solution for $x(t)$ at noise levels
    $\sigma_0 \in \{0,1,2,5,10\}\%$.}
\end{subfigure}

\vspace{0.6em}

\begin{subfigure}[t]{\textwidth}
    \centering
    \includegraphics[width=1.1\textwidth]{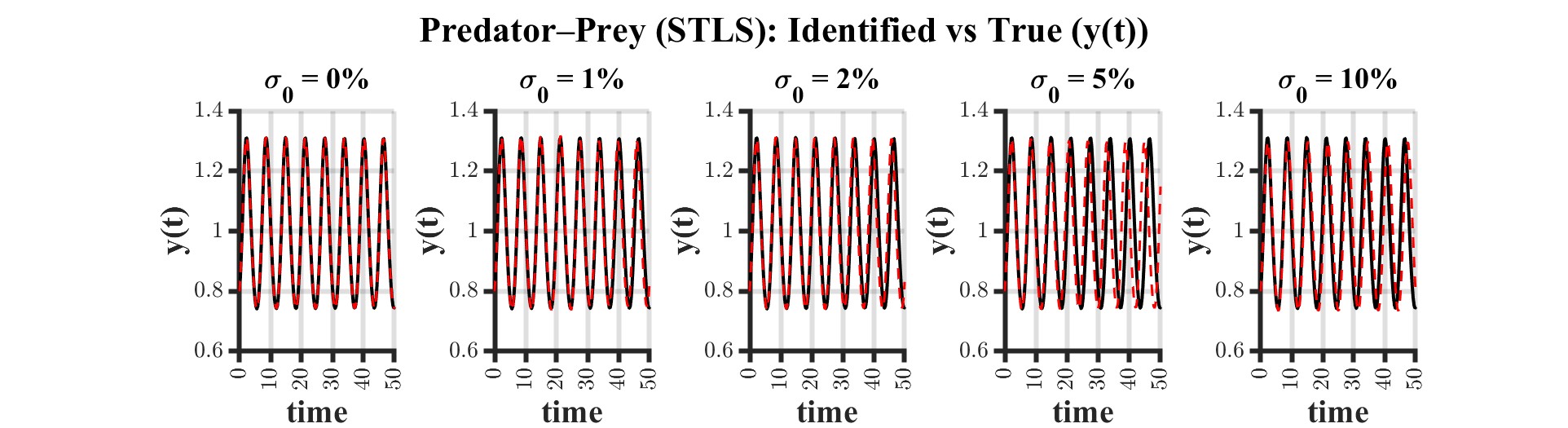} 
    \caption{Identified STLS model vs. true solution for $y(t)$ at noise levels
    $\sigma_0 \in \{0,1,2,5,10\}\%$.}
\end{subfigure}
\vspace{0.6em}
\begin{subfigure}[t]{\textwidth}
    \centering
    \includegraphics[width=1.1\textwidth]{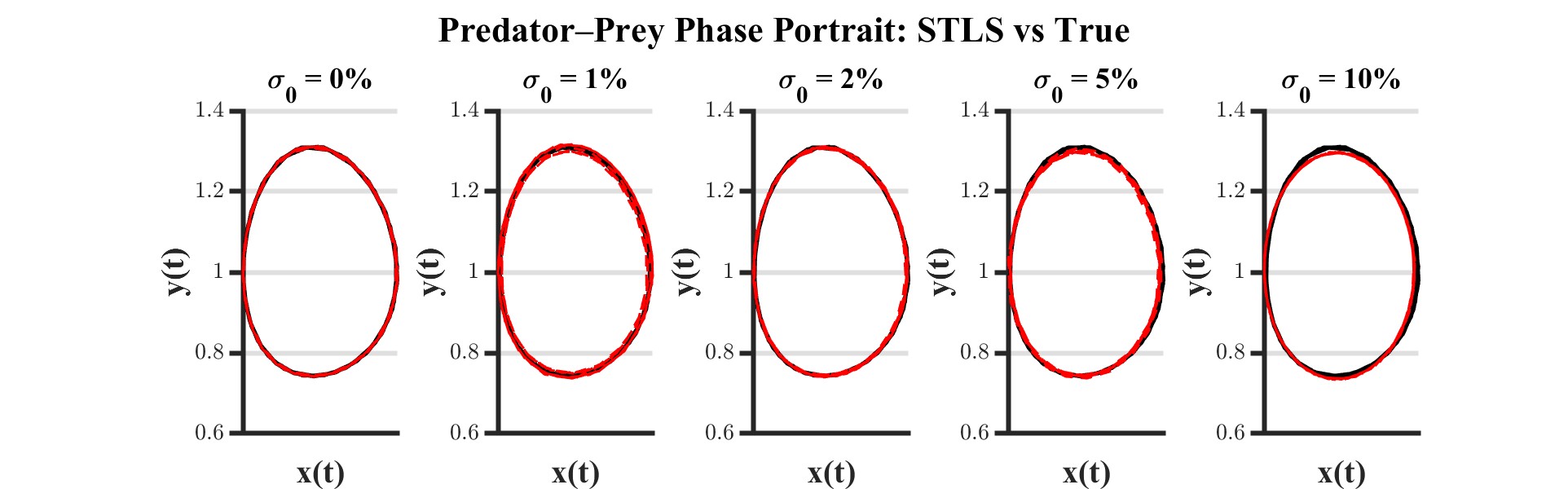}
    \caption{Phase portraits $(x(t),y(t))$ comparing the true trajectory
    (black solid) and the STLS-identified model (red dashed) for increasing
    noise levels $\sigma_0 \in \{0,1,2,5,10\}\%$.}
\end{subfigure}
\caption{Predator--prey system $x'=x-xy$, $y'=xy-y$ with initial conditions $x(0)=1.2$ and $y(0)=0.8$. Comparison between the true solution (black solid) and the STLS-identified model (red dashed) for increasing measurement noise levels. The figure shows the time-series of $x(t)$ and $y(t)$ together with the corresponding phase portraits.}
\label{fig:predprey-stls-timeseries}
\end{figure}

Overall, STLS identifies the predator--prey equations in the absence of noise and, for $\sigma_0>0$, provides approximations of the vector field along the observed trajectory whose accuracy decreases as the noise increases. Although the recovered coefficients may differ substantially from the true sparse representation, the identified models can reproduce the observed dynamics reasonably well at lower noise levels. In this example, the average relative error is therefore a more informative measure of how well the vector field is approximated along the trajectory than a direct comparison of the recovered coefficients. However, because the coefficients are large and nearly cancel, the identified models are not expected to be accurate away from the observed orbit. Simulating them forward from a perturbed initial condition would test this directly.

\begin{table}
\centering
\caption{Monte Carlo simulation results for the predator--prey system
$x' = x - xy$, $y' = xy - y$ with initial conditions $x(0)=1.2$ and $y(0)=0.8$.
The optimization problem is solved using the LASSO algorithm with
$M=1000$ Monte Carlo simulations and a two--dimensional monomial library
up to total degree $3$.
The table lists the true coefficients $\hat{\omega}$ (first 10 basis functions),
the Monte Carlo averages of the identified coefficients, and the average
relative error (ARE) for each noise level $\sigma_0$.}
\label{tab:LASSO-predator-prey-deg3}
\small
\setlength{\tabcolsep}{4pt}
\begin{tabular}{lcccccccccc}
\toprule
 & $1$ & $x$ & $y$ & $x^2$ & $xy$ & $y^2$ & $x^3$ & $x^2y$ & $xy^2$ & $y^3$ \\
\midrule
$\hat{\omega}$ (true, $x'$)
& 0 & 1 & 0 & 0 & $-1$ & 0 & 0 & 0 & 0 & 0 \\
$\hat{\omega}$ (true, $y'$)
& 0 & 0 & $-1$ & 0 & 1 & 0 & 0 & 0 & 0 & 0 \\
\midrule

\multicolumn{11}{c}{$\sigma_0 = 0\% \quad
\mathrm{ARE}_{x'} = 0.24\%,\;
\mathrm{ARE}_{y'} = 0.24\%$} \\
$\frac{1}{M}\sum \omega^{(i)}\;(x')$
& 0 & 0.7574 & $-0.2424$ & 0 & 0 & 0 & 0 & $-0.2473$ & $-0.2475$ & 0 \\
$\frac{1}{M}\sum \omega^{(i)}\;(y')$
& 0 & 0.2426 & $-0.7576$ & 0 & 0 & 0 & 0 & 0.2473 & 0.2475 & 0 \\
\midrule

\multicolumn{11}{c}{$\sigma_0 = 1\% \quad
\mathrm{ARE}_{x'} = 5.07\%,\;
\mathrm{ARE}_{y'} = 4.97\%$} \\
$\frac{1}{M}\sum \omega^{(i)}\;(x')$
& 0 & 0.8368 & 0.2158 & 0 & $-0.7144$ & $-0.3873$ & $-0.0509$
& 0.1719 & $-0.3050$ & 0.2318 \\
$\frac{1}{M}\sum \omega^{(i)}\;(y')$
& 0 & $-1.0380$ & 0.0495 & 1.2183 & 0.6451 & $-0.8925$
& $-0.5910$ & 0.6032 & $-0.4349$ & 0.4391 \\
\midrule

\multicolumn{11}{c}{$\sigma_0 = 2\% \quad
\mathrm{ARE}_{x'} = 10.09\%,\;
\mathrm{ARE}_{y'} = 10.13\%$} \\
$\frac{1}{M}\sum \omega^{(i)}\;(x')$
& 0 & 0.8589 & 0.0993 & 0.0055 & $-0.6925$ & $-0.2308$
& $-0.0852$ & 0.2273 & $-0.3624$ & 0.1825 \\
$\frac{1}{M}\sum \omega^{(i)}\;(y')$
& 0 & 0.0490 & $-0.9260$ & 0 & 0.7560 & 0
& 0.0077 & 0.0494 & 0.0585 & 0 \\
\midrule

\multicolumn{11}{c}{$\sigma_0 = 5\% \quad
\mathrm{ARE}_{x'} = 22.04\%,\;
\mathrm{ARE}_{y'} = 22.48\%$} \\
$\frac{1}{M}\sum \omega^{(i)}\;(x')$
& 0 & $-3.8835$ & 5.0408 & 3.9622 & 0.7848 & $-6.0647$
& $-1.9613$ & 2.0233 & $-2.7824$ & 2.8831 \\
$\frac{1}{M}\sum \omega^{(i)}\;(y')$
& 0 & $-2.4084$ & 1.1653 & 3.9518 & $-1.7802$ & $-0.7113$
& $-2.2287$ & 2.8770 & $-1.6402$ & 0.7723 \\
\midrule

\multicolumn{11}{c}{$\sigma_0 = 10\% \quad
\mathrm{ARE}_{x'} = 41.92\%,\;
\mathrm{ARE}_{y'} = 41.61\%$} \\
$\frac{1}{M}\sum \omega^{(i)}\;(x')$
& 0 & $-1.8102$ & 3.1424 & 1.5639 & 1.0199 & $-4.3437$
& $-0.8522$ & 1.0624 & $-1.7624$ & 1.9820 \\
$\frac{1}{M}\sum \omega^{(i)}\;(y')$
& 0 & $-3.2696$ & 1.9398 & 4.4691 & $-1.0182$ & $-1.7010$
& $-2.0187$ & 1.7567 & $-1.0589$ & 0.8974 \\
\bottomrule
\end{tabular}
\end{table}

The Monte Carlo results obtained using the LASSO-based identification
procedure are summarized in Table~\ref{tab:LASSO-predator-prey-deg3}.
In the absence of measurement noise ($\sigma_0=0\%$), the average
relative errors are approximately $0.24\%$ for both the $x'$ and $y'$
equations. However, LASSO does not recover the exact sparse coefficient
representation. In particular, the interaction term $xy$, which appears in both
true equations, is assigned a zero coefficient. Instead, LASSO selects a
different combination of the terms $x$, $y$, $x^2y$, and $xy^2$. Despite
this substantial difference in coefficient representation, the resulting
vector field closely approximates the true vector field along the sampled trajectory.

In the noise-free case, the identified LASSO equations satisfy
\[
x'_{\mathrm{LASSO}}+y'_{\mathrm{LASSO}}=x-y,
\]
which is identical to the sum of the true governing equations. Although neither recovered equation individually matches its true counterpart, the higher-order terms $x^2y$ and $xy^2$ appear with equal magnitudes and opposite signs in the two equations, causing them to cancel to the reported numerical precision when the equations are added. This observation illustrates that different coefficient representations can generate nearly identical vector fields along the observed trajectory, further highlighting the nonuniqueness of sparse system identification.

At $\sigma_0=1\%$, the average relative errors increase to $5.07\%$ for
$x'$ and $4.97\%$ for $y'$. For the $x'$ equation, the coefficients of
$x$ and $xy$ are $0.8368$ and $-0.7144$, respectively, while several
additional monomials acquire nonzero coefficients. For the $y'$ equation,
the true terms are not individually recovered: the coefficient of $y$ is
$0.0495$ rather than $-1$, and the coefficient of $xy$ is $0.6451$
rather than $1$. The low derivative error therefore results from the
combined contribution of several correlated library terms rather than
accurate recovery of the individual coefficients.

At $\sigma_0=2\%$, the average relative errors are approximately $10.1\%$
for both equations. The coefficient of $y$ in the identified $y'$
equation is relatively close to its true value, with an estimated value
of $-0.9260$, and the coefficient of $xy$ is $0.7560$. Nevertheless,
additional terms remain active, and the exact sparse structure is not
recovered.

At the higher noise levels, the identified coefficient vectors become
increasingly variable and differ substantially from the true model. At
$\sigma_0=5\%$, the average relative errors increase to $22.04\%$ for
$x'$ and $22.48\%$ for $y'$. At $\sigma_0=10\%$, they reach $41.92\%$
and $41.61\%$, respectively. Several coefficients also change sign as the
noise level increases. For example, the coefficient of $xy$ in the
identified $x'$ equation changes from negative values at $1\%$ and $2\%$
noise to positive values at $5\%$ and $10\%$ noise. Thus, the coefficient
estimates do not approach the true values in a monotone manner.

\begin{figure}
\centering

\begin{subfigure}[t]{\textwidth}
    \centering
    \includegraphics[width=\textwidth]{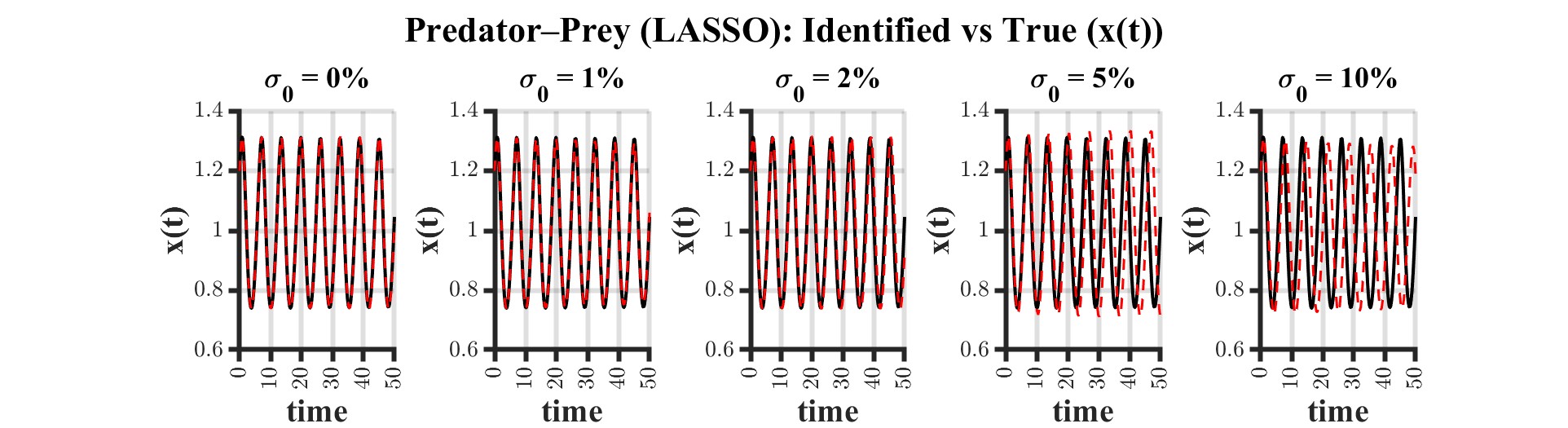} 
    \caption{Identified LASSO model vs. true solution for $x(t)$ at noise levels
    $\sigma_0 \in \{0,1,2,5,10\}\%$.}
\end{subfigure}

\vspace{0.6em}

\begin{subfigure}[t]{\textwidth}
    \centering
    \includegraphics[width=\textwidth]{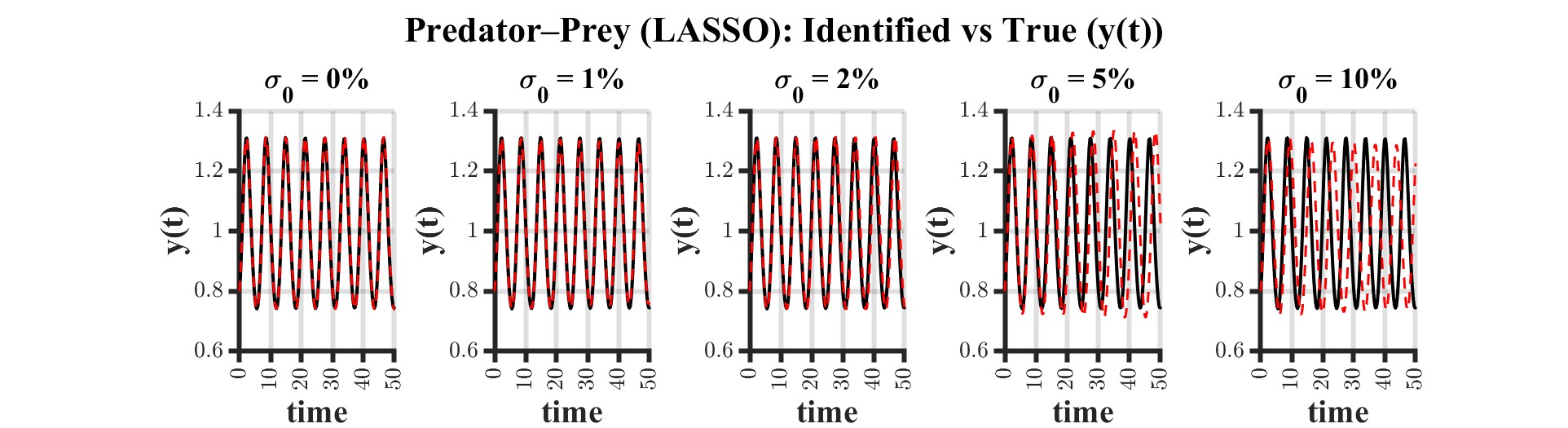} 
    \caption{Identified LASSO model vs. true solution for $y(t)$ at noise levels
    $\sigma_0 \in \{0,1,2,5,10\}\%$.}
\end{subfigure}

\vspace{0.6em}

\begin{subfigure}[t]{\textwidth}
    \centering
    \includegraphics[width=\textwidth]{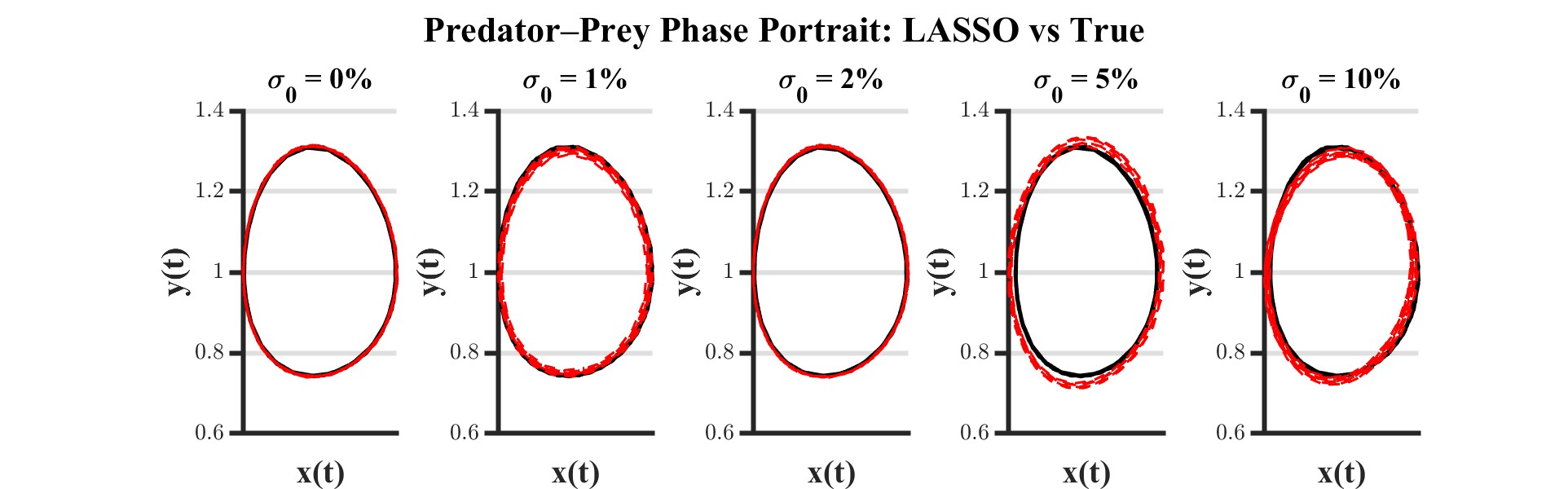}
    \caption{Phase portraits $(x(t),y(t))$ comparing the true trajectory
    (black solid) and the LASSO-identified model (red dashed) for increasing
    noise levels $\sigma_0 \in \{0,1,2,5,10\}\%$.}
\end{subfigure}
\caption{Predator--prey system $x'=x-xy$, $y'=xy-y$ with initial conditions $x(0)=1.2$ and $y(0)=0.8$. Comparison between the true solution (black solid) and the LASSO-identified model (red dashed) for increasing measurement noise levels. The figure shows the time-series of $x(t)$ and $y(t)$ together with the corresponding phase portraits.}
\label{fig:predprey-lasso-timeseries}
\end{figure}

Figure~\ref{fig:predprey-lasso-timeseries} compares the trajectories and phase portraits generated by the LASSO-identified models with the true solution under increasing measurement noise. In the absence of measurement noise, the identified and true trajectories are nearly indistinguishable despite differences in the recovered coefficient vectors. At the $1\%$ and $2\%$ noise levels, the identified models continue to reproduce the periodic oscillations and the corresponding phase portraits with good agreement. As the measurement noise increases to $5\%$ and $10\%$, larger discrepancies between the identified and true trajectories become apparent. Nevertheless, the identified models preserve the characteristic oscillatory behavior and the closed-orbit structure of the predator--prey system. These observations are consistent with the increasing average relative errors reported in Table~\ref{tab:LASSO-predator-prey-deg3}.

These results show that LASSO can provide a relatively accurate approximation of the vector field without recovering the exact governing
equations. As in the STLS results, the strong correlation and ill-conditioning of the polynomial library along a single trajectory
allow different combinations of monomials to produce similar derivative
values. The coefficients reported in the table are also Monte Carlo
averages, so they combine coefficient vectors whose selected supports may
differ among realizations. Consequently, the average relative error and
trajectory reconstruction should be considered together with coefficient
and support recovery when assessing identification performance.

\textbf{Example 4: HIV Within-Host Model.}

We consider the standard three-dimensional within-host HIV model describing the interactions among healthy CD4$^+$ T cells, infected CD4$^+$ T cells, and free virus particles:
\begin{equation}
\begin{aligned}
T'   &= s - dT - \beta VT, \\
T_i' &= \beta VT - \delta T_i, \\
V'   &= pT_i - cV,
\end{aligned}
\label{eq:HIV_within}
\end{equation}
where $T(t)$ denotes the concentration of healthy CD4$^+$ T cells, $T_i(t)$ denotes the concentration of infected CD4$^+$ T cells, and $V(t)$ denotes the concentration of free virus particles. The model parameters represent the production rate of healthy T cells ($s$; we avoid the more common symbol $\lambda$ to prevent confusion with the regularization parameter), the natural death rate of healthy T cells ($d$), the infection rate ($\beta$), the death rate of infected T cells ($\delta$), the viral production rate ($p$), and the viral clearance rate ($c$).

For the numerical simulations, the parameter values are chosen as
\[
s = 100, \qquad
d = 0.01, \qquad
\beta = 5 \times 10^{-4}, \qquad
\delta = 0.5, \qquad
p = 500, \qquad
c = 10.
\]
The initial conditions are given by
\[
T(0)=10^4, \qquad
T_i(0)=0, \qquad
V(0)=1.
\]
Synthetic data were generated over $t\in[0,50]$. Table~\ref{tab:STLS_HIV_deg3} summarizes the Monte Carlo results obtained using STLS with a three-dimensional monomial library containing all monomials up to total degree three. For each noise level, $M=1000$ Monte Carlo simulations were performed.

In the absence of measurement noise ($\sigma_0=0\%$), STLS exactly recovers the governing equations. The identified coefficient vectors coincide exactly with the true coefficient vectors for all three equations, and the average relative errors are zero, demonstrating exact recovery of both the sparse structure and the model parameters.
The recovered model remains largely unchanged as the measurement noise increases. At $\sigma_0=1\%$, the average relative errors are only $0.008\%$, $0.008\%$, and $0.004\%$ for the $T'$, $T_i'$, and $V'$ equations, respectively. The recovered coefficients remain essentially identical to their true values, with only negligible perturbations in the constant terms. Similarly, at $\sigma_0=2\%$ and $5\%$, the average relative errors remain below $0.05\%$ for all three equations, and the correct sparse structure of the HIV model is preserved. The few additional coefficients that appear are negligible compared with the dominant coefficients. At the highest noise level considered ($\sigma_0=10\%$), STLS still identifies the biologically important interaction terms. In particular, the infection term $-\beta TV$ in the $T'$ equation, the corresponding infection term $+\beta TV$ in the $T_i'$ equation, and the viral production and clearance terms $pT_i-cV$ in the $V'$ equation are all recovered. Although several additional monomials become active and the constant and linear coefficients in the $T'$ and $T_i'$ equations deviate from their true values, the average relative errors remain small, with values of $0.252\%$, $0.283\%$, and $0.039\%$ for the $T'$, $T_i'$, and $V'$ equations, respectively. Unlike the predator--prey example, no substantial coefficient ambiguity is observed at low and moderate noise levels. For the simulated HIV trajectory considered here, which is a transient approaching a steady state rather than a periodic orbit, the data appear to contain sufficient information to distinguish the dominant monomials in the candidate library, allowing STLS to recover both the correct sparse support and accurate coefficient estimates. This conclusion should be read together with the noise scaling noted above. Only at the highest noise level do noticeable deviations from the true coefficient vectors appear. Overall, for the parameter values and trajectory considered here, the correct sparse structure of the HIV within-host model is recovered across all noise levels, while noticeable deviations in the recovered coefficients appear only at $\sigma_0=10\%$.

Next, we apply LASSO to the HIV within-host model
using the same polynomial library of total degree
three. The constant term is treated as an unpenalized
intercept, while the remaining terms are standardized
before applying LASSO. The regularization parameter
is selected using 10-fold cross-validation with the
one-standard-error rule. The selected terms are then
refitted using ordinary least squares, together with
the intercept.

Table~\ref{tab:LASSO_HIV_deg3_intercept} presents
the Monte Carlo results. In contrast to STLS, LASSO
does not recover the original HIV model even when
the data are noise-free. At $\sigma_0=0$, the
identified system, based on the Monte Carlo averaged
coefficients, is approximately
\begin{equation}
\label{eq:HIV_LASSO_identified}
\begin{aligned}
T' &= 99.4599 - 0.00050026\,TV,\\
T_i' &= 9.1014 - 0.0099283\,V
       + 0.00044274\,TT_i
       + 0.00045231\,TV,\\
V' &= -4413 - 0.034997\,V
      + 0.0094412\,TV.
\end{aligned}
\end{equation}

For the $T'$ equation, LASSO identifies the infection
term $TV$ with a coefficient close to its true
value of $-0.0005$, but it does not recover the
linear loss term $-0.01T$. The estimated constant
is 99.4599 rather than 100. Despite the missing
term, the ARE is only 0.15156\% in the noise-free
case. Thus, the recovered equation approximates
the derivative along the observed trajectory
closely, although its structure differs from
the original equation.

For the $T_i'$ equation, LASSO also retains the
infection term $TV$, with an estimated coefficient
of approximately $0.00045231$, compared with
the true value of $0.0005$. However, the loss
term $-0.5T_i$ is missing. Instead, the recovered
equation contains the additional terms $V$ and
$TT_i$, together with a nonzero constant.
The ARE remains close to 2.06\% across all
noise levels. Therefore, the recovered equation
provides a relatively close approximation of
the derivative along the observed trajectory,
despite containing terms that are not present
in the original model.

The largest discrepancy occurs in the $V'$
equation. The true equation contains the viral
production term $500T_i$ and the clearance
term $-10V$. LASSO does not recover the $T_i$
term and estimates a negative coefficient
of $-0.034997$ for $V$, much smaller in magnitude
than the true coefficient of $-10$.
It also introduces the interaction term $TV$
and a large negative constant, neither of
which appears in the original equation.
The ARE is approximately 77.69\% even
in the absence of measurement noise.
In this case, the recovered equation differs
substantially from the original model and
does not approximate the true derivative
accurately. A plausible explanation is near-collinearity induced by the time-scale separation of the model. Viral clearance is fast ($c=10\gg\delta=0.5$), so after a short transient the virus is in quasi-steady state, $V\approx (p/c)\,T_i=50\,T_i$. The columns $T_i$ and $V$ are then nearly proportional, and the true right-hand side $pT_i-cV$ is a small difference of two large, nearly cancelling terms. A sparsity-promoting penalty, combined with the 1-SE rule, can then prefer a model that omits one of the two terms. Because this failure occurs at $\sigma_0=0$, it reflects the selection procedure and the information in the trajectory rather than measurement noise.

The estimated coefficients change very little
as the measurement noise increases. The ARE
for $T'$ increases from 0.15156\% to 0.17205\%,
while the errors for $T_i'$ and $V'$ remain
approximately 2.06\% and 77.69\%,
respectively. Since the differences between
the recovered and true equations are already
present when $\sigma_0=0$, they cannot be
attributed to measurement noise alone.

Comparing the two methods, STLS recovers
the original HIV model exactly in the
noise-free case and retains its main
governing terms as the noise increases.
LASSO, however, identifies different
equations even without measurement noise.
The results for $T'$ and $T_i'$ show that
relatively small derivative errors can
occur without recovery of the correct
equation structure. In contrast, the
large error for $V'$ shows that the
alternative terms selected by LASSO
do not always provide a good approximation
of the true derivatives. For this HIV
example, STLS recovers the governing
equations more accurately than LASSO
under the settings considered.

\begin{table}[H]
\centering
\caption{Monte Carlo averaged coefficients for the HIV within-host model using a multivariate monomial library (total degree $\le 3$) and STLS with $M=1000$ replicates. Basis functions are ordered as
$\{1,T,T_i,V,T^2,TT_i,TV,T_i^2,T_iV,V^2,
T^3,T^2T_i,T^2V,TT_i^2,TT_iV,TV^2,
T_i^3,T_i^2V,T_iV^2,V^3\}$; only the constant, linear and quadratic terms are shown.}

\label{tab:STLS_HIV_deg3}
\small
\setlength{\tabcolsep}{3pt}
\resizebox{\textwidth}{!}{%
\begin{tabular}{lcccccccccc}
\toprule
& $1$ & $T$ & $T_i$ & $V$ & $T^2$ & $TT_i$ & $TV$ & $T_i^2$ & $T_iV$ & $V^2$ \\
\midrule

$\hat{\omega}$ (true, $T'$)
& 100 & $-0.01$ & 0 & 0 & 0 & 0 & $-0.0005$ & 0 & 0 & 0 \\

$\hat{\omega}$ (true, $T_i'$)
& 0 & 0 & $-0.5$ & 0 & 0 & 0 & $0.0005$ & 0 & 0 & 0 \\

$\hat{\omega}$ (true, $V'$)
& 0 & 0 & 500 & $-10$ & 0 & 0 & 0 & 0 & 0 & 0 \\

\midrule

\multicolumn{11}{c}{$\sigma_0=0\% \quad
\mathrm{ARE}_{T'}=0\%,\;
\mathrm{ARE}_{T_i'}=0\%,\;
\mathrm{ARE}_{V'}=0\%$} \\

$\frac{1}{M}\sum_{i=1}^{M}\omega^{(i)}\;(T')$
& 100 & $-0.0100$ & 0 & 0 & 0 & 0 & $-0.0005$ & 0 & 0 & 0 \\

$\frac{1}{M}\sum_{i=1}^{M}\omega^{(i)}\;(T_i')$
& 0 & 0 & $-0.5$ & 0 & 0 & 0 & $0.0005$ & 0 & 0 & 0 \\

$\frac{1}{M}\sum_{i=1}^{M}\omega^{(i)}\;(V')$
& 0 & 0 & 500 & $-10$ & 0 & 0 & 0 & 0 & 0 & 0 \\

\midrule

\multicolumn{11}{c}{$\sigma_0=1\% \quad
\mathrm{ARE}_{T'}=0.008\%,\;
\mathrm{ARE}_{T_i'}=0.008\%,\;
\mathrm{ARE}_{V'}=0.004\%$} \\

$\frac{1}{M}\sum_{i=1}^{M}\omega^{(i)}\;(T')$
& 100 & $-0.01$ & 0 & 0 & 0 & 0 & $-0.0005$ & 0 & 0 & 0 \\

$\frac{1}{M}\sum_{i=1}^{M}\omega^{(i)}\;(T_i')$
& $-0.0001$ & 0 & $-0.5$ & 0 & 0 & 0 & $0.0005$ & 0 & 0 & 0 \\

$\frac{1}{M}\sum_{i=1}^{M}\omega^{(i)}\;(V')$
& 0.0010 & 0 & 500 & $-10$ & 0 & 0 & 0 & 0 & 0 & 0 \\

\midrule

\multicolumn{11}{c}{$\sigma_0=2\% \quad
\mathrm{ARE}_{T'}=0.016\%,\;
\mathrm{ARE}_{T_i'}=0.016\%,\;
\mathrm{ARE}_{V'}=0.008\%$} \\

$\frac{1}{M}\sum_{i=1}^{M}\omega^{(i)}\;(T')$
& 99.9990 & $-0.01$ & 0 & 0 & 0 & 0 & $-0.0005$ & 0 & 0 & 0 \\

$\frac{1}{M}\sum_{i=1}^{M}\omega^{(i)}\;(T_i')$
& 0 & 0 & $-0.5$ & 0 & 0 & 0 & $0.0005$ & 0 & 0 & 0 \\

$\frac{1}{M}\sum_{i=1}^{M}\omega^{(i)}\;(V')$
& 0.0033 & 0 & 500 & $-10$ & 0 & 0 & 0 & 0 & 0 & 0 \\

\midrule

\multicolumn{11}{c}{$\sigma_0=5\% \quad
\mathrm{ARE}_{T'}=0.042\%,\;
\mathrm{ARE}_{T_i'}=0.041\%,\;
\mathrm{ARE}_{V'}=0.019\%$} \\

$\frac{1}{M}\sum_{i=1}^{M}\omega^{(i)}\;(T')$
& 99.9940 & $-0.0099$ & 0 & 0 & 0 & 0 & $-0.0005$ & 0 & 0 & 0 \\

$\frac{1}{M}\sum_{i=1}^{M}\omega^{(i)}\;(T_i')$
& 0 & 0 & $-0.5$ & 0 & 0 & 0 & $0.0005$ & 0 & 0 & 0 \\

$\frac{1}{M}\sum_{i=1}^{M}\omega^{(i)}\;(V')$
& 0.0153 & 0 & 500 & $-10$ & 0 & 0 & 0 & 0 & 0 & 0 \\

\midrule

\multicolumn{11}{c}{$\sigma_0=10\% \quad
\mathrm{ARE}_{T'}=0.252\%,\;
\mathrm{ARE}_{T_i'}=0.283\%,\;
\mathrm{ARE}_{V'}=0.039\%$} \\

$\frac{1}{M}\sum_{i=1}^{M}\omega^{(i)}\;(T')$
& 70.6850 & 0.3540 & 1.9096 & $-0.0360$ & 0 & $-0.0003$ & $-0.0005$ & $-0.0002$ & 0 & 0 \\

$\frac{1}{M}\sum_{i=1}^{M}\omega^{(i)}\;(T_i')$
& 34.001 & $-0.4222$ & $-2.7151$ & 0.0418 & 0 & 0.0004 & 0.0005 & 0.0002 & 0 & 0 \\

$\frac{1}{M}\sum_{i=1}^{M}\omega^{(i)}\;(V')$
& 0.0063 & 0 & 500 & $-10$ & 0 & 0 & 0 & 0 & 0 & 0 \\

\bottomrule
\end{tabular}
}
\end{table}

\begin{table}[H]
\centering
\caption{Monte Carlo averaged coefficients for the HIV within-host model
using a multivariate monomial library (total degree $\leq 3$) and LASSO
with an estimated intercept and $M=1000$ replicates over $t\in[0,50]$.
Basis functions are ordered as
$\{1,T,T_i,V,T^2,TT_i,TV,T_i^2,T_iV,V^2,
T^3,T^2T_i,T^2V,TT_i^2,TT_iV,TV^2,
T_i^3,T_i^2V,T_iV^2,V^3\}$.
The cubic terms are omitted from the table because their
Monte Carlo averaged coefficients are zero for all noise levels.}
\label{tab:LASSO_HIV_deg3_intercept}

\small
\setlength{\tabcolsep}{3pt}
\resizebox{\textwidth}{!}{%
\begin{tabular}{lcccccccccc}
\toprule
& $1$ & $T$ & $T_i$ & $V$ & $T^2$ & $TT_i$
& $TV$ & $T_i^2$ & $T_iV$ & $V^2$ \\
\midrule

$\hat{\omega}$ (true, $T'$)
& 100 & $-0.01$ & 0 & 0 & 0 & 0
& $-5\times10^{-4}$ & 0 & 0 & 0 \\

$\hat{\omega}$ (true, $T_i'$)
& 0 & 0 & $-0.5$ & 0 & 0 & 0
& $5\times10^{-4}$ & 0 & 0 & 0 \\

$\hat{\omega}$ (true, $V'$)
& 0 & 0 & 500 & $-10$ & 0 & 0
& 0 & 0 & 0 & 0 \\

\midrule

\multicolumn{11}{c}{$\sigma_0=0\% \quad
\mathrm{ARE}_{T'}=0.15156\%,\;
\mathrm{ARE}_{T_i'}=2.0611\%,\;
\mathrm{ARE}_{V'}=77.6860\%$} \\

$\frac{1}{M}\sum_{i=1}^{M}\omega^{(i)}\;(T')$
& 99.4599 & 0 & 0 & 0 & 0 & 0
& $-5.0026\times10^{-4}$ & 0 & 0 & 0 \\

$\frac{1}{M}\sum_{i=1}^{M}\omega^{(i)}\;(T_i')$
& 9.1014 & 0 & 0 & $-0.0099283$ & 0
& $4.4274\times10^{-4}$
& $4.5231\times10^{-4}$ & 0 & 0 & 0 \\

$\frac{1}{M}\sum_{i=1}^{M}\omega^{(i)}\;(V')$
& $-4413$ & 0 & 0 & $-0.034997$ & 0 & 0
& $9.4412\times10^{-3}$ & 0 & 0 & 0 \\

\midrule

\multicolumn{11}{c}{$\sigma_0=1\% \quad
\mathrm{ARE}_{T'}=0.15178\%,\;
\mathrm{ARE}_{T_i'}=2.0611\%,\;
\mathrm{ARE}_{V'}=77.6860\%$} \\

$\frac{1}{M}\sum_{i=1}^{M}\omega^{(i)}\;(T')$
& 99.4599 & 0 & 0 & 0 & 0 & 0
& $-5.0026\times10^{-4}$ & 0 & 0 & 0 \\

$\frac{1}{M}\sum_{i=1}^{M}\omega^{(i)}\;(T_i')$
& 9.1013 & 0 & 0 & $-0.0099283$ & 0
& $4.4274\times10^{-4}$
& $4.5231\times10^{-4}$ & 0 & 0 & 0 \\

$\frac{1}{M}\sum_{i=1}^{M}\omega^{(i)}\;(V')$
& $-4413$ & 0 & 0 & $-0.034997$ & 0 & 0
& $9.4412\times10^{-3}$ & 0 & 0 & 0 \\

\midrule

\multicolumn{11}{c}{$\sigma_0=2\% \quad
\mathrm{ARE}_{T'}=0.15244\%,\;
\mathrm{ARE}_{T_i'}=2.0612\%,\;
\mathrm{ARE}_{V'}=77.6860\%$} \\

$\frac{1}{M}\sum_{i=1}^{M}\omega^{(i)}\;(T')$
& 99.4600 & 0 & 0 & 0 & 0 & 0
& $-5.0026\times10^{-4}$ & 0 & 0 & 0 \\

$\frac{1}{M}\sum_{i=1}^{M}\omega^{(i)}\;(T_i')$
& 9.1013 & 0 & 0 & $-0.0099283$ & 0
& $4.4275\times10^{-4}$
& $4.5231\times10^{-4}$ & 0 & 0 & 0 \\

$\frac{1}{M}\sum_{i=1}^{M}\omega^{(i)}\;(V')$
& $-4413$ & 0 & 0 & $-0.034997$ & 0 & 0
& $9.4412\times10^{-3}$ & 0 & 0 & 0 \\

\midrule

\multicolumn{11}{c}{$\sigma_0=5\% \quad
\mathrm{ARE}_{T'}=0.15692\%,\;
\mathrm{ARE}_{T_i'}=2.0614\%,\;
\mathrm{ARE}_{V'}=77.6860\%$} \\

$\frac{1}{M}\sum_{i=1}^{M}\omega^{(i)}\;(T')$
& 99.4603 & 0 & 0 & 0 & 0 & 0
& $-5.0026\times10^{-4}$ & 0 & 0 & 0 \\

$\frac{1}{M}\sum_{i=1}^{M}\omega^{(i)}\;(T_i')$
& 9.1022 & 0 & 0 & $-0.0099284$ & 0
& $4.4278\times10^{-4}$
& $4.5230\times10^{-4}$ & 0 & 0 & 0 \\

$\frac{1}{M}\sum_{i=1}^{M}\omega^{(i)}\;(V')$
& $-4412.9$ & 0 & 0 & $-0.034997$ & 0 & 0
& $9.4412\times10^{-3}$ & 0 & 0 & 0 \\

\midrule

\multicolumn{11}{c}{$\sigma_0=10\% \quad
\mathrm{ARE}_{T'}=0.17205\%,\;
\mathrm{ARE}_{T_i'}=2.0625\%,\;
\mathrm{ARE}_{V'}=77.6860\%$} \\

$\frac{1}{M}\sum_{i=1}^{M}\omega^{(i)}\;(T')$
& 99.4593 & 0 & 0 & 0 & 0 & 0
& $-5.0026\times10^{-4}$ & 0 & 0 & 0 \\

$\frac{1}{M}\sum_{i=1}^{M}\omega^{(i)}\;(T_i')$
& 9.1037 & 0 & 0 & $-0.0099284$ & 0
& $4.4287\times10^{-4}$
& $4.5230\times10^{-4}$ & 0 & 0 & 0 \\

$\frac{1}{M}\sum_{i=1}^{M}\omega^{(i)}\;(V')$
& $-4413$ & 0 & 0 & $-0.034996$ & 0 & 0
& $9.4412\times10^{-3}$ & 0 & 0 & 0 \\

\bottomrule
\end{tabular}
}
\end{table}

\section{Conclusion}\label{sec:conclusion}
Recovering dynamical systems from data is a central challenge in mathematical biology, where observational data are often available but the underlying mathematical model is not, and constructing such models typically requires numerous assumptions. Recovering governing equations from sparse, noisy, and partially observed data remains a long-term research objective. In this article, we consider the more favorable setting in which all state variables are observed, densely sampled, and possibly contaminated with measurement noise, and in which exact derivatives are available.

We argue that recovering governing equations from data is, in general, an \textbf{ill-posed problem}, and we identify and investigate distinct sources of this ill-posedness. When the vector field is known on an open set, or when the data are sufficiently rich, the right-hand side of
\begin{equation}
    \mathbf{x}' = f(\mathbf{x}) \label{eq:ode}
\end{equation}
is structurally functionally identifiable \cite{Baker}. Our counterexample does not contradict this result. Instead, it shows what happens when its assumptions fail in a way that is common in practice: a single trajectory that is confined to an algebraic constraint set and therefore reveals $f$ only on a one-dimensional subset of the state space. In that case, the right-hand side of~\eqref{eq:ode} admits infinitely many exact representations, given explicitly by \eqref{eq:family}. If the constraint were known, the two-dimensional problem could be reduced to a one-dimensional one whose right-hand side is identifiable. This auxiliary knowledge is typically unavailable, however, so a practitioner may unknowingly face a problem that is non-identifiable from the available data. The situation is not pathological. Constraints among the state variables arise naturally in mathematical biology, for instance through a conserved total population, and closely related near-degeneracies arise from first integrals, as in the predator--prey example, and from time-scale separation, as in the HIV example. The ambiguity can be removed by collecting data from several trajectories that explore different invariant sets.

Beyond the non-identifiability caused by multiple exact representations, we investigate the uncertainty in sparse identification from noisy time-series data, which is a second and independent source of ill-posedness. Using a Monte Carlo simulation framework, we quantify the effects of measurement noise on equation discovery via Sequential Thresholded Least Squares (STLS) and the Least Absolute Shrinkage and Selection Operator (LASSO). We introduce the average relative error (ARE) as a quantitative measure of model recovery, together with a simple, interpretable convention for classifying the reliability of identified models. As discussed in Remark~\ref{rem:ARE}, the ARE has a noise floor that depends on the system, and a low ARE can coincide with a structurally incorrect model; the classification should therefore be used together with structural and trajectory-based checks.

The numerical examples demonstrate that the recoverability of governing equations depends strongly on both the structure of the underlying dynamical system and the geometry of the observed trajectory. For the logistic model, both STLS and LASSO accurately recovered the governing equation at low noise levels. At the highest noise level, however, LASSO identified an alternative cubic model that preserves the qualitative dynamics and produces a nearly indistinguishable trajectory (Figure~\ref{fig:logistic_comparison}) while differing structurally from the true model. This one-dimensional example illustrates \textit{practical non-identifiability}: models with distinct right-hand sides can produce solutions that are nearly indistinguishable when the data are corrupted by noise.

The linear oscillator and predator--prey examples further reveal that equation discovery from a single observed trajectory may not be unique, as different sparse polynomial vector fields can generate identical or nearly identical dynamics over the observation window. These examples also demonstrate that accurate recovery of the governing dynamics does not necessarily imply unique recovery of the coefficient vectors --- a subtle but important distinction. In contrast, the HIV within-host model exhibited stable and consistent recovery with STLS across all noise levels considered, suggesting that, for this system, the observed trajectory and candidate library together contain sufficient information to uniquely identify the dominant governing terms. In summary, these examples underscore that the performance of sparse equation discovery depends not only on the level of measurement noise, but critically on the intrinsic structure of the dynamical system and the informational content of the available observations.

Comparing the two methods, STLS recovered the true model structure more often than LASSO in the logistic, predator--prey, and HIV examples, whereas for the linear oscillator LASSO recovered the parsimonious model in the noise-free case and attained lower AREs. These comparisons come with an important caveat. In our experiments, the STLS threshold was fixed separately for each example with knowledge of the data-generating model, whereas the LASSO parameter was selected by cross-validation. The STLS results therefore represent a favorably tuned case, and the oscillator example shows that the outcome can hinge on the threshold value. Selecting the STLS threshold by a data-driven criterion would make the comparison symmetric.

Several extensions would strengthen the conclusions. First, the regression targets here are exact derivatives; repeating the analysis with derivatives estimated from the noisy data (e.g., by Savitzky--Golay filtering, smoothing splines, or total-variation regularized differentiation) would quantify the additional uncertainty that arises in practice. Second, reporting the selection frequency of each library term and the dispersion of the coefficients and of the ARE across Monte Carlo realizations would complement the averaged coefficients, which can appear dense even when individual realizations are sparse. Third, the cross-validation used to tune LASSO assigns time points to folds at random. Densely sampled time series are strongly autocorrelated, so blocked (contiguous) folds would give a more conservative choice of the regularization parameter. Finally, validating identified models by forward simulation from initial conditions not used for fitting, and using data from several trajectories, would directly test whether a model that fits the observed trajectory has identified the governing equations.

\bibliographystyle{unsrt}
\bibliography{library_v1}
\appendix
\section{STLS Algorithm}\label{app:stls}
Algorithm~\ref{alg1} is applied separately to each equation $j$ and each Monte Carlo realization $i$; we write $\Phi=\Phi(\tilde{\mathbf{x}}_i)$ and $z=x_j'$.
\begin{algorithm}[H]
\caption{Sequential Thresholded Least Squares \cite{Brunton2016}}
\label{alg1}
\begin{algorithmic}[1]
\State $S \gets \{0,1,\ldots,n\}$ \Comment{active set: all library terms}
\State $\omega \gets \arg\min_{v}\|z-\Phi v\|_2$ \Comment{initial least-squares fit}
\For{$\ell = 1$ to $\ell_{\max}=12$}
    \State $S \gets \{k : |\omega_k|\ge\lambda\}$ \Comment{hard thresholding}
    \State $\omega_k \gets 0$ for all $k\notin S$
    \State $\omega_S \gets \arg\min_{v}\|z-\Phi_{:,S}\,v\|_2$ \Comment{refit on active columns}
    \If{$S$ is unchanged from the previous iteration}
        \State \textbf{break}
    \EndIf
\EndFor
\State \Return $\omega$
\end{algorithmic}
\end{algorithm}

\section{Sensitivity of STLS to Threshold Selection and Observation Window}\label{app:sensitivity}

The baseline STLS results for the logistic model presented in Section~\ref{sec:experiments} were obtained using the threshold parameter $\lambda=0.08$ over the observation interval $t\in[0,8]$. To assess the sensitivity of the recovered model to the choice of threshold, we repeated the Monte Carlo simulations using $\lambda=0.05$ and $\lambda=0.10$ while keeping the observation interval fixed at $t\in[0,8]$. We also examined the effect of extending the observation interval to $t\in[0,20]$ while retaining the baseline threshold $\lambda=0.08$. Tables~\ref{tab:STLS_logistic_lambda005}, \ref{tab:STLS_logistic_lambda010}, and~\ref{tab:STLS_logistic_t20} summarize the corresponding results.

Reducing the threshold to $\lambda=0.05$ produces slightly lower average relative errors (AREs) at low and moderate noise levels but results in substantial degradation at $\sigma_0=10\%$, where several spurious polynomial terms are retained and the $\mathrm{ARE}$ nearly doubles relative to the baseline. Increasing the threshold to $\lambda=0.10$ preserves the correct sparse model structure across all noise levels, with errors comparable to the baseline at $\sigma_0=2\%$ and $10\%$ but larger at $\sigma_0=1\%$ ($9.6\%$ versus $2.93\%$) and $5\%$ ($17.3\%$ versus $14.95\%$). The ARE at $\sigma_0=1\%$ exceeds that at $\sigma_0=2\%$ for this threshold, presumably because the coefficients of the retained terms are themselves close to the threshold in some realizations.

Extending the observation interval from $t\in[0,8]$ to $t\in[0,20]$ does not improve recovery accuracy. Larger AREs are observed at every nonzero noise level, and at $\sigma_0=10\%$ the averaged model acquires spurious $x^3$ and $x^4$ terms. A plausible reason is that the additional data lie almost entirely near the carrying capacity, where the monomial columns are nearly collinear, so the extra samples add little information about the shape of $f$. Overall, these results indicate that the quantitative recovery depends on both the threshold parameter and the observation window, while the primary conclusion remains unchanged: increasing measurement noise reduces the reliability of sparse model identification. Table~\ref{tab:STLS-linear-oscillator-lam008} reports the corresponding threshold-sensitivity result for the linear oscillator discussed in Example~2.

\begin{table}[H]
\centering
\caption{Monte Carlo simulation results for the logistic differential equation
$x' = r x (1-x/K)$ with $r=2$ and $K=4$, obtained using the STLS algorithm
with threshold parameter $\lambda = 0.05$ over the observation interval
$t\in[0,8]$. All remaining settings are identical to the baseline experiment,
including $M=1000$ Monte Carlo simulations and a normalized monomial library.}
\begin{tabular}{lcccccccccc}
\toprule
& 1 & $x$ & $x^2$ & $x^3$ & $x^4$ & $x^5$ & $x^6$ & $x^7$ & $x^8$ & $x^9$ \\
\midrule
$\hat{\omega}$ (true value) 
& 0 & 2 & -0.5 & 0 & 0 & 0 & 0 & 0 & 0 & 0 \\
\midrule

\multicolumn{11}{c}{$\sigma_0 = 0\%$ \quad $\mathrm{ARE}$ = 0\%} \\
$\D\frac{1}{M} \sum_{i=1}^M \omega^{(i)}$
& 0 & 2 & -0.5 & 0 & 0 & 0 & 0 & 0 & 0 & 0 \\
\midrule

\multicolumn{11}{c}{$\sigma_0 = 1\%$ \quad $\mathrm{ARE}$ = 2.5\%} \\
$\D\frac{1}{M} \sum_{i=1}^M \omega^{(i)}$
& 0 & 1.9772 &   -0.4838 &  -0.0027 & 0 & 0 & 0 & 0 & 0 & 0 \\

\midrule
\multicolumn{11}{c}{$\sigma_0 = 2\%$ \quad $\mathrm{ARE}$ = 4.4\%} \\
$\D\frac{1}{M} \sum_{i=1}^M \omega^{(i)}$
& 0 & 1.9852 &  -0.4910 &  -0.0013 & 0 & 0 & 0 & 0 & 0 & 0 \\

\midrule
\multicolumn{11}{c}{$\sigma_0 = 5\%$ \quad $\mathrm{ARE}$ = 10.5\%} \\
$\D\frac{1}{M} \sum_{i=1}^M \omega^{(i)}$
& 0 &  1.9757 & -0.4935 & 0 & 0 & 0 & 0 & 0 & 0 & 0 \\

\midrule
\multicolumn{11}{c}{$\sigma_0 = 10\%$ \quad $\mathrm{ARE}$ = 39.4\%} \\
$\D\frac{1}{M} \sum_{i=1}^M \omega^{(i)}$
& 0.2823 &   0.9686 &   0.0189 &  -0.1354 &   0.0170  & 0 & 0 & 0 & 0 & 0 \\

\bottomrule
\end{tabular}
\label{tab:STLS_logistic_lambda005}
\end{table}

\begin{table}[H]
\centering
\caption{Monte Carlo simulation results for the logistic differential equation
$x' = r x (1-x/K)$ with $r=2$ and $K=4$, obtained using the STLS algorithm
with threshold parameter $\lambda = 0.10$ over the observation interval
$t\in[0,8]$. All remaining settings are identical to the baseline experiment,
including $M=1000$ Monte Carlo simulations and a normalized monomial library.}
\begin{tabular}{lcccccccccc}
\toprule
& 1 & $x$ & $x^2$ & $x^3$ & $x^4$ & $x^5$ & $x^6$ & $x^7$ & $x^8$ & $x^9$ \\
\midrule
$\hat{\omega}$ (true value)
& 0 & 2 & -0.5 & 0 & 0 & 0 & 0 & 0 & 0 & 0 \\
\midrule

\multicolumn{11}{c}{$\sigma_0 = 0\%$ \quad $\mathrm{ARE}$ = 0\%} \\
$\displaystyle\frac{1}{M} \sum_{i=1}^M \omega^{(i)}$
& 0 & 2 & -0.5 & 0 & 0 & 0 & 0 & 0 & 0 & 0 \\
\midrule

\multicolumn{11}{c}{$\sigma_0 = 1\%$ \quad $\mathrm{ARE}$ = 9.6\%} \\
$\displaystyle\frac{1}{M} \sum_{i=1}^M \omega^{(i)}$
& 0 & 1.8404 & -0.4578 & 0 & 0 & 0 & 0 & 0 & 0 & 0 \\
\midrule

\multicolumn{11}{c}{$\sigma_0 = 2\%$ \quad $\mathrm{ARE}$ = 5.4\%} \\
$\displaystyle\frac{1}{M} \sum_{i=1}^M \omega^{(i)}$
& 0 & 1.9716 & -0.4925 & 0 & 0 & 0 & 0 & 0 & 0 & 0 \\
\midrule

\multicolumn{11}{c}{$\sigma_0 = 5\%$ \quad $\mathrm{ARE}$ = 17.3\%} \\
$\displaystyle\frac{1}{M} \sum_{i=1}^M \omega^{(i)}$
& 0 & 1.8191 & -0.4520 & 0 & 0 & 0 & 0 & 0 & 0 & 0 \\
\midrule

\multicolumn{11}{c}{$\sigma_0 = 10\%$ \quad $\mathrm{ARE}$= 21.0\%} \\
$\displaystyle\frac{1}{M} \sum_{i=1}^M \omega^{(i)}$
& 0 & 1.8993 & -0.4728 & 0 & 0 & 0 & 0 & 0 & 0 & 0 \\
\bottomrule
\end{tabular}
\label{tab:STLS_logistic_lambda010}
\end{table}

\begin{table}[H]
\centering
\caption{Monte Carlo simulation results for the logistic differential equation
$x' = r x (1-x/K)$ with $r=2$ and $K=4$, obtained using the STLS algorithm
with threshold parameter $\lambda = 0.08$ over the extended observation interval
$t\in[0,20]$. All remaining settings are identical to the baseline experiment,
including $M=1000$ Monte Carlo simulations and a normalized monomial library.}
\label{tab:STLS_logistic_t20}
\begin{tabular}{lcccccccccc}
\toprule
& $1$ & $x$ & $x^2$ & $x^3$ & $x^4$ & $x^5$ & $x^6$ & $x^7$ & $x^8$ & $x^9$ \\
\midrule
$\hat{\omega}$ (true value)
& 0 & 2 & $-0.5$ & 0 & 0 & 0 & 0 & 0 & 0 & 0 \\
\midrule

\multicolumn{11}{c}{$\sigma_0 = 0\% \quad \mathrm{ARE} = 0\%$} \\
$\displaystyle \frac{1}{M}\sum_{i=1}^{M}\omega^{(i)}$
& 0 & 2.0000 & $-0.5000$ & 0 & 0 & 0 & 0 & 0 & 0 & 0 \\
\midrule

\multicolumn{11}{c}{$\sigma_0 = 1\% \quad \mathrm{ARE} = 3.67\%$} \\
$\displaystyle \frac{1}{M}\sum_{i=1}^{M}\omega^{(i)}$
& 0 & 1.9972 & $-0.4993$ & 0 & 0 & 0 & 0 & 0 & 0 & 0 \\
\midrule

\multicolumn{11}{c}{$\sigma_0 = 2\% \quad \mathrm{ARE} = 7.33\%$} \\
$\displaystyle \frac{1}{M}\sum_{i=1}^{M}\omega^{(i)}$
& 0 & 1.9890 & $-0.4972$ & 0 & 0 & 0 & 0 & 0 & 0 & 0 \\
\midrule

\multicolumn{11}{c}{$\sigma_0 = 5\% \quad \mathrm{ARE} = 18.06\%$} \\
$\displaystyle \frac{1}{M}\sum_{i=1}^{M}\omega^{(i)}$
& 0 & 1.9334 & $-0.4830$ & 0 & 0 & 0 & 0 & 0 & 0 & 0 \\
\midrule

\multicolumn{11}{c}{$\sigma_0 = 10\% \quad \mathrm{ARE} = 23.92\%$} \\
$\displaystyle \frac{1}{M}\sum_{i=1}^{M}\omega^{(i)}$
& 0 & 1.2246 & 0.6815 & $-0.5217$ & 0.0687 & 0 & 0 & 0 & 0 & 0 \\
\bottomrule
\end{tabular}
\end{table}
\begin{table}[!htbp]
\centering
\caption{Monte Carlo simulation results for the linear oscillator
$x'=-y$, $y'=x$ with initial conditions $x(0)=1$ and $y(0)=0$.
The optimization problem is solved using the STLS algorithm with
threshold parameter $\lambda=0.08$, $M=1000$ Monte Carlo simulations,
and a two--dimensional monomial library up to total degree $3$.
The table lists the true coefficients $\hat{\omega}$ (first 10 basis
functions), the Monte Carlo averages of the identified coefficients,
and the average relative error (ARE) for each noise level $\sigma_0$.}
\label{tab:STLS-linear-oscillator-lam008}

\small
\setlength{\tabcolsep}{4pt}
\begin{tabular}{lcccccccccc}
\toprule
 & $1$ & $x$ & $y$ & $x^2$ & $xy$ & $y^2$ & $x^3$ & $x^2y$ & $xy^2$ & $y^3$ \\
\midrule
$\hat{\omega}$ (true, $x'$)
& 0 & 0 & $-1$ & 0 & 0 & 0 & 0 & 0 & 0 & 0 \\
$\hat{\omega}$ (true, $y'$)
& 0 & 1 & 0 & 0 & 0 & 0 & 0 & 0 & 0 & 0 \\
\midrule

\multicolumn{11}{c}{$\sigma_0 = 0\% \quad
\mathrm{ARE}_{x'}=0\%,\;
\mathrm{ARE}_{y'}=0\%$} \\
$\displaystyle \frac{1}{M}\sum_{i=1}^M \omega^{(i)} \;(x')$
& 0 & 0 & 0 & 0 & 0 & 0 & 0 & $-1$ & 0 & $-1$ \\
$\displaystyle \frac{1}{M}\sum_{i=1}^M \omega^{(i)} \;(y')$
& 0 & 0 & 0 & 0 & 0 & 0 & 1 & 0 & 1 & 0 \\
\midrule

\multicolumn{11}{c}{$\sigma_0 = 1\% \quad
\mathrm{ARE}_{x'}=0.98\%,\;
\mathrm{ARE}_{y'}=1.02\%$} \\
$\displaystyle \frac{1}{M}\sum_{i=1}^M \omega^{(i)} \;(x')$
& 0 & 0 & $-1.4997$ & 0 & 0 & 0 & 0 & 0.49965 & 0 & 0.49961 \\
$\displaystyle \frac{1}{M}\sum_{i=1}^M \omega^{(i)} \;(y')$
& 0 & 1.4994 & 0 & 0 & 0 & 0 & $-0.49931$ & 0 & $-0.49935$ & 0 \\
\midrule

\multicolumn{11}{c}{$\sigma_0 = 2\% \quad
\mathrm{ARE}_{x'}=1.97\%,\;
\mathrm{ARE}_{y'}=2.04\%$} \\
$\displaystyle \frac{1}{M}\sum_{i=1}^M \omega^{(i)} \;(x')$
& 0 & 0 & $-1.4989$ & 0 & 0 & 0 & 0 & 0.49859 & 0 & 0.49853 \\
$\displaystyle \frac{1}{M}\sum_{i=1}^M \omega^{(i)} \;(y')$
& 0 & 1.4988 & 0 & 0 & 0 & 0 & $-0.49841$ & 0 & $-0.49856$ & 0 \\
\midrule

\multicolumn{11}{c}{$\sigma_0 = 5\% \quad
\mathrm{ARE}_{x'}=4.94\%,\;
\mathrm{ARE}_{y'}=5.12\%$} \\
$\displaystyle \frac{1}{M}\sum_{i=1}^M \omega^{(i)} \;(x')$
& 0 & 0 & $-1.4939$ & 0 & 0 & 0 & 0 & 0.49173 & 0 & 0.49132 \\
$\displaystyle \frac{1}{M}\sum_{i=1}^M \omega^{(i)} \;(y')$
& 0 & 1.4934 & 0 & 0 & 0 & 0 & $-0.49083$ & 0 & $-0.49183$ & 0 \\
\midrule

\multicolumn{11}{c}{$\sigma_0 = 10\% \quad
\mathrm{ARE}_{x'}=10.05\%,\;
\mathrm{ARE}_{y'}=10.40\%$} \\
$\displaystyle \frac{1}{M}\sum_{i=1}^M \omega^{(i)} \;(x')$
& 0 & 0 & $-1.4762$ & 0 & 0 & 0 & 0 & 0.46838 & 0 & 0.46733 \\
$\displaystyle \frac{1}{M}\sum_{i=1}^M \omega^{(i)} \;(y')$
& 0 & 1.4740 & 0 & 0 & 0 & 0 & $-0.46531$ & 0 & $-0.46879$ & 0 \\
\bottomrule
\end{tabular}
\end{table}


\end{document}